\documentclass[11pt,reqno]{amsart}
\usepackage[a4paper,textwidth=468pt,textheight=665pt,centering,
  headheight=15pt,headsep=12pt,footskip=18pt]{geometry}
\usepackage{iftex}
\ifPDFTeX
  \usepackage[T1]{fontenc}
\fi
\usepackage{amssymb,mathtools}
\usepackage{etoolbox}
\usepackage{xcolor}
\usepackage{hyperref}
\hypersetup{colorlinks=true,allcolors=blue,linktoc=all,bookmarksnumbered=true,
  pdftitle={Periodic points and local rigidity of skew shifts on the two-torus},
  pdfkeywords={Skew shifts, local rigidity, periodic points, commuting diffeomorphisms},
  pdfauthor={Dingxuan Tang and Zhiming Li}}

\numberwithin{equation}{section}
\newtheorem{theorem}{Theorem}

\newtheorem{corollary}[theorem]{Corollary}
\newtheorem{proposition}{Proposition}[section]
\newtheorem{lemma}[proposition]{Lemma}
\theoremstyle{remark}
\newtheorem*{remark}{Remark}
\theoremstyle{plain}
\newcommand{\T}{{\mathbb{T}}}
\newcommand{\R}{{\mathbb{R}}}
\newcommand{\Z}{{\mathbb{Z}}}
\newcommand{\Id}{\operatorname{Id}}
\newcommand{\dd}{\mathrm{d}}
\newcommand{\ee}{\mathrm{e}}
\newcommand{\ii}{\mathrm{i}}
\newcommand{\diver}{\operatorname{div}}

\makeatletter
\patchcmd{\@maketitle}{\dimen@34\p@}{\dimen@22\p@}{}{}
\patchcmd{\abstract}{\leftmargin3pc}{\leftmargin.8pc}{}{}
\renewcommand*{\l@section}{\@tocline{1}{3pt}{0pt}{1.8em}{\bfseries}}
\renewcommand*{\l@subsection}{\@tocline{2}{0pt}{1.8em}{2.45em}{}}
\renewcommand{\subsection}{\@startsection{subsection}{2}{\z@}%
  {.7\linespacing\@plus.4\linespacing}{.35\linespacing}{\normalfont\bfseries}}
\makeatother

\apptocmd{\thebibliography}{\setlength{\itemsep}{.35em}}{}{}
\begin{document}
\title[Periodic points and rigidity of skew shifts]
  {\Large Periodic points and local rigidity\\[2pt]of skew shifts on the two-torus}
\author[D. Tang]{Dingxuan Tang}
\address{College of Science, Northwest A\&F University, Yangling, Shaanxi 712100, China}
\email{\href{mailto:usagi.tang@gmail.com}{usagi.tang@gmail.com}}
\author[Z. Li]{Zhiming Li}
\address{School of Mathematics, Northwest University, Xi'an 710127, China}
\email{\href{mailto:china-lizhiming@163.com}{china-lizhiming@163.com}}
\thanks{Zhiming Li is the corresponding author.}
\subjclass[2020]{37C15, 37C25, 37C85}
\keywords{Skew shifts, local rigidity, periodic points, commuting diffeomorphisms}

\begin{abstract}
\small
Consider the skew shift $a(x,y)=(x+\alpha,y+x)$ and the vertical
translation \mbox{$b(x,y)=(x,y+\beta)$} on the two-torus.
Let $F=a+f$ be smooth and area-preserving with $f$ of mean zero.
For Diophantine $\alpha$ and $f$ small in a fixed $C^r$ norm,
we prove that $F$ is conjugate to $a$ by a smooth area-preserving
diffeomorphism if and only if $F$ has no periodic points.
If $\alpha$ is irrational, $f$ is $C^1$-small and $F$ has no periodic
points, we bound the Fourier obstructions for the first component of
the linearized conjugacy equation by $C\|f\|_{C^1}^{6/5}$ at all
nonzero vertical frequencies.

Let $F,G$ be commuting smooth area-preserving diffeomorphisms
with lifts \mbox{$\widetilde F=a+(0,c)+f$} and
\mbox{$\widetilde G=b+(\xi,0)+g$}, where $f,g$ are periodic of mean zero.
If $\alpha,\beta$ are irrational, $F$ has no periodic points
without any smallness assumption. If $\alpha$ is also Diophantine, the pair
is smoothly conjugate to $(a,b)$ for sufficiently small
$\|f\|_{C^r}$, with no size restriction on $g$. This answers a question of Damjanovi\'c,
Fayad and Saprykina on KAM rigidity.
\end{abstract}

\maketitle
\pdfbookmark[1]{\contentsname}{printed-contents}
\begingroup
  \hypersetup{linkcolor=black}
  \small\tableofcontents
\endgroup
\section{Introduction}

Let $\T=\R/\Z$ and $\alpha,\beta\in\R$. On $\T^2$ consider the
skew shift and the vertical translation
\[
 a(x,y)=(x+\alpha,y+x),\qquad b(x,y)=(x,y+\beta).
\]
The maps $a$ and $b$ commute. Damjanovi\'c, Fayad and Saprykina
\cite[Proposition~7]{DFS} proved that the resulting action is
KAM-rigid when both angles are Diophantine. More precisely, if
$F=a+f$ and $G=b+g$ are commuting smooth area-preserving
diffeomorphisms and $f,g$ are sufficiently small and have mean zero,
a single smooth area-preserving change of coordinates conjugates
$(F,G)$ to $(a,b)$. They asked whether the same conclusion holds
when $\alpha$ is Diophantine and $\beta$ is Liouville
\cite[Question~2]{DFS}. We prove that for irrational $\alpha,\beta$
the action is KAM-rigid if and only if $\alpha$ is Diophantine
(Corollary~\ref{cor:kam}).

In fact, when $\alpha$ is Diophantine and $\beta$ is irrational,
only the perturbation of $a$ needs to be small. Indeed,
commutation rules out periodic points of $F$ as soon as both angles
are irrational, without any smallness assumption. The main difficulty is
to turn the absence of periodic points into estimates for the
infinitely many Fourier obstructions to solving the linearized
conjugacy equation for $F$. Estimating these obstructions directly
from commutation leads to the divisors $\ee^{2\pi\ii k\beta}-1$,
$k\ne0$, whose reciprocals admit no polynomial bound for Liouville
$\beta$. We avoid these divisors by estimating the slope of an
invariant line field for $F$. Since the estimate uses only $F$,
it also yields a criterion for smooth conjugacy of a single
perturbed skew shift.

\subsection{Main results}

For a Diophantine translation of a torus, Karaliolios
\cite{Karaliolios18} proved that a sufficiently small smooth
perturbation is smoothly conjugate to the translation if some
invariant probability measure of the perturbed map has the original
rotation vector. For the skew shift, fixing the mean horizontal
displacement leaves open the possibility of periodic orbits.
Indeed, if $\alpha$ is irrational, $a$ has no periodic points
since the first coordinate of $a^n(x,y)$ is $x+n\alpha$.
Yet composing $a$ on the right with the shear
$(x,y)\mapsto(x+t\sin 2\pi y,y)$ gives an area-preserving
perturbation of mean zero with periodic points for every sufficiently
small $t\ne0$ (see \eqref{eq:shear}). For Diophantine $\alpha$,
Theorem~\ref{thm:single} identifies periodic points as the only
obstruction to smooth conjugacy among sufficiently small smooth
area-preserving perturbations of mean zero.

We write $FG=F\circ G$ and use the same letter for a torus map
and a specified lift when no confusion can arise. Thus $F=a+f$
means that $F$ has a lift of this form with $f$ periodic.
Throughout, periodic functions on $\R^2$ are $\Z^2$-periodic.
Let $\lambda$ denote normalized Lebesgue measure on $\T^2$.
For each integer $r\ge0$ we write $\langle f\rangle=\int_{\T^2}f\,\dd\lambda,$ and $\|f\|_r=\max_{|\mu|\le r}\sup_{z\in\T^2}|\partial^\mu f(z)|.$

For a vector-valued function $v=(v_i)$ we take
$\|v\|_r=\max_i\|v_i\|_r$.
We call $\alpha$ \emph{Diophantine} if there are $\gamma,\tau>0$ such that
\begin{equation}\label{eq:dio}
 |\ee^{2\pi\ii m\alpha}-1|\ge\gamma |m|^{-\tau}
 \quad\text{for every }m\in\Z\setminus\{0\}.
\end{equation}
An irrational number that is not Diophantine is called \emph{Liouville}.

\begin{theorem}\label{thm:single}
Let $\alpha$ be Diophantine. There exist an integer $r_0\ge1$ and
$\varepsilon_0>0$ with the following property. Let $F=a+f$ be a
$C^\infty$ area-preserving diffeomorphism of $\T^2$ with $\langle f\rangle=0$ and $\|f\|_{r_0}<\varepsilon_0.$

Then $F$ has no periodic points if and only if there exists a $C^\infty$
area-preserving diffeomorphism $H$ of $\T^2$, homotopic to the identity,
such that $HFH^{-1}=a$.
\end{theorem}

The conjugacy also determines the regularity of the invariant
foliation of $F$. Indeed, if $F$ in Theorem~\ref{thm:single} has
no periodic points, its horizontal rotation set is $\{\alpha\}$
by Lemma~\ref{lem:twist}. The theorem of Addas-Zanata and Lazaro
Aguirre \cite[Theorem~A]{AZLA} then gives an $F$-invariant foliation
by Lipschitz graphs $x=\varphi(y)$. At the end of
Section~\ref{sec:iteration} we identify its leaves with the curves
$H^{-1}(\{t\}\times\T)$, $t\in\T$. Thus the foliation is smooth.

We next give a condition under which commutation forces $F$ to
have no periodic points. We formulate it in terms of the mean
displacements of the lifts. Let $A=Da=\begin{pmatrix}1&0\\1&1\end{pmatrix}$ and use the same letter for the induced torus automorphism.
Suppose that $F$ and $G$ are homotopic to $A$ and $\Id$, respectively.
Any lifts $\widetilde F,\widetilde G$ satisfy
\[
 \widetilde F(z+\ell)=\widetilde F(z)+A\ell,\qquad
 \widetilde G(z+\ell)=\widetilde G(z)+\ell
 \quad (\ell\in\Z^2).
\]
Define the periodic functions $u_F,u_G$ and the parameters
$\alpha,c,\xi,\beta$ by
\begin{equation}\label{eq:mean-data}
 \begin{aligned}
 u_F(z)&=\widetilde F(z)-Az, & \langle u_F\rangle&=(\alpha,c),\\
 u_G(z)&=\widetilde G(z)-z, & \langle u_G\rangle&=(\xi,\beta).
 \end{aligned}
\end{equation}
Changing a lift adds a constant integer vector to the corresponding
periodic function. Hence $\alpha$ and $\beta$ are well defined
modulo $1$, and $f^\circ\coloneqq u_F-\langle u_F\rangle$ is
independent of the lift.

\begin{theorem}\label{thm:action}
Let $F,G$ be commuting $C^\infty$ area-preserving diffeomorphisms
of $\T^2$, homotopic to $A$ and $\Id$, respectively. Suppose that
$\alpha$ and $\beta$ in \eqref{eq:mean-data} are irrational.
\begin{enumerate}
\renewcommand{\labelenumi}{\textup{(\roman{enumi})}}
\item $F$ has no periodic points.
\item Suppose in addition that $\alpha$ is Diophantine and take
$r_0,\varepsilon_0$ as in Theorem~\ref{thm:single}. If $\|f^\circ\|_{r_0}=\|u_F-\langle u_F\rangle\|_{r_0}<\varepsilon_0,$ then there is a $C^\infty$ area-preserving diffeomorphism $H$
of $\T^2$, homotopic to the identity, such that $HFH^{-1}=a$ and $HGH^{-1}=b.$
\end{enumerate}
\end{theorem}

Part~\textup{(i)} holds without any smallness assumption on either
map. In part~\textup{(ii)} only $f^\circ$ has to be small, and the
constants $r_0,\varepsilon_0$ are independent of $\beta$.
Indeed, after normalizing the lifts, we apply
Theorem~\ref{thm:single} to $F$. Commutation, the mean displacement
of $G$ and ergodicity of $a$ then imply that the same change of
coordinates conjugates $G$ to $b$.

A related result for $\alpha=0$, when $a$ reduces to the shear $A$,
was proved by Chen, Damjanovi\'c and Petkovi\'c
\cite[Corollary~D]{CDP22}. For Diophantine $\beta$ they obtained
simultaneous smooth linearization of sufficiently small commuting
perturbations of $A$ and $b$ under two additional hypotheses.
The perturbed shear must have the intersection property, and the
perturbed translation must admit a Lipschitz semiconjugacy to the
circle rotation $y\mapsto y+\beta$.

\subsection{KAM rigidity and the arithmetic conditions}

We now return to the question of Damjanovi\'c, Fayad and Saprykina.
Following \cite[Definition~3]{DFS}, we say that the action generated
by $a,b$ is \emph{KAM-rigid} if there exist an integer $r_0\ge1$ and
$\varepsilon>0$ with the following property. Let $r\ge r_0$ be an integer.
If smooth area-preserving diffeomorphisms $F=a+f$ and $G=b+g$ satisfy
\begin{equation}\label{eq:DFS}
 FG=GF,\qquad \langle f\rangle=\langle g\rangle=0,\qquad
 \max\{\|f\|_r,\|g\|_r\}\le\varepsilon,
\end{equation}
then a smooth area-preserving diffeomorphism $H$ with lift $\Id+h$,
$h$ periodic, conjugates $(F,G)$ to $(a,b)$.

If $\alpha$ is Diophantine and $\beta$ is irrational,
Theorem~\ref{thm:action}(ii) gives this conclusion.
For Liouville $\alpha$, the counterexample in
\cite[Section~1.5]{DFS} leaves $b$ fixed and replaces $a$ by $F_\varphi(x,y)=(x+\alpha,y+x+\varphi(x)).$ Here $\varphi\in C^\infty(\T,\R)$ has mean zero. As we show in
Section~\ref{sec:corollary}, a smooth conjugacy to $a$ homotopic to
the identity would give a smooth solution of
$\psi(x+\alpha)-\psi(x)=\varphi(x)$. For Liouville $\alpha$ one
can choose $\varphi$ arbitrarily small in any prescribed $C^r$ norm
so that this equation has no smooth solution. Since $F_\varphi$
has no periodic points, this example also shows that the Diophantine
hypothesis in Theorem~\ref{thm:single} is essential.

\begin{corollary}\label{cor:kam}
Let $\alpha$ and $\beta$ be irrational. The action generated by
$a$ and $b$ is KAM-rigid if and only if $\alpha$ is~Diophantine.
\end{corollary}

For commuting orientation-preserving $C^\infty$ circle diffeomorphisms
with rotation numbers $\alpha,\beta$, the simultaneous Diophantine
condition
\[
 \max\big\{|\ee^{2\pi\ii q\alpha}-1|,|\ee^{2\pi\ii q\beta}-1|\big\}
 \ge c|q|^{-\tau}
 \quad(q\in\Z\setminus\{0\})
\]
for some $c,\tau>0$ suffices for simultaneous smooth conjugacy
to rotations. Moser \cite{Moser90} proved the local result, and
Fayad and Khanin \cite[Theorem~1]{FK09} removed the smallness
assumption. If one angle is Diophantine and the other is Liouville,
this condition holds in either order. For the action on $\T^2$,
Corollary~\ref{cor:kam} gives KAM rigidity in exactly one of the
two cases, namely when the Diophantine angle is $\alpha$.

\subsection{Outline of the proofs}

\noindent\textit{The small divisors for the commuting pair.}
After the change of lift and the translation in
\eqref{eq:normal-form}, write $F=a+f$, $f=(u,v)$, and $G=b+g$,
$g=(g_1,g_2)$. By \eqref{eq:liftcomm} these lifts commute on
$\R^2$ and $\langle f\rangle=\langle g\rangle=0$.

With $H=\Id-X$, the linearization of $HF=aH$ at $X=0$, $f=0$
is $X\circ a-AX=f$. Consider its first component
$X_1\circ a-X_1=u$. Composition with $a$ sends the frequency
$(m,k)$ to $(m+k,k)$.
For $k\ne0$, choose one representative $(m_0,k)$ of each orbit
as in \eqref{eq:orbits}. With the weights $\omega_j$ in
\eqref{eq:weights}, the sum $D_{m_0,k}(w)=\sum_{j\in\Z}\omega_j\widehat w(m_0+jk,k)$ telescopes to zero when $w=h\circ a-h$ with $h$ smooth. Here
$\widehat w(m,k)$ denotes the Fourier coefficient of $w$ at $(m,k)$.
Thus a smooth solution requires $D_{m_0,k}(u)=0$ on every such orbit.

Damjanovi\'c and Katok \cite[Sections~4.4--4.5]{DK10} used
commutation to estimate cohomological obstructions for higher-rank
partially hyperbolic actions by toral automorphisms.
To see what this approach gives here, write the first component
of $FG=GF$ as
\[
 u\circ b-u=g_1\circ a-g_1+E,\qquad
 E=g_1\circ F-g_1\circ a+u\circ b-u\circ G .
\]
Since composition with $b$ multiplies every mode on the orbit by
$\ee^{2\pi\ii k\beta}$, we obtain $(\ee^{2\pi\ii k\beta}-1)D_{m_0,k}(u)=D_{m_0,k}(E).$

For Diophantine $\beta$, the reciprocal of the factor on the left
is bounded in modulus by $C|k|^\tau$ for some $C,\tau>0$
\cite[Lemma~25, (51)--(52)]{DFS}. To treat Liouville $\beta$
we estimate $D_{m_0,k}(u)$ without using $G$.

\smallskip\noindent\textit{From aperiodicity to a Fourier estimate.}
In Section~\ref{sec:obs} we consider $F$ alone. Assume that $\alpha$
is irrational, $F$ preserves area and has no periodic points,
$\langle f\rangle=0$ and $\epsilon=\|f\|_1$ is sufficiently small.
Lemma~\ref{lem:twist} shows that the horizontal rotation set of $F$
is $\{\alpha\}$. Using the topological twist condition for the
iterates of $F$ given by \cite[Corollary~B]{AZLA}, we then prove
that $\partial_x(\pi_2 F^n)>0$ for all $n\ge1$, where
$\pi_2(x,y)=y$. This allows us to compare the slopes of the lines
$DF^n(F^{-n}z)\R(1,0)$. Their limit as $n\to\infty$ is a
$DF$-invariant line $\R(s(z),1)$. By Lemma~\ref{lem:slope}, $\|s\|_{L^2}\le C\epsilon$ and $\|u_y-(s\circ F-s)\|_{L^1}\le C\epsilon^2.$

The slope $s$ is measurable. To compare $s\circ F$ with $s\circ a$
without differentiating $s$, we make the change of variables
$z\mapsto a^{-1}Fz=z+A^{-1}f(z)$ in the Fourier integrals.
For $k\ne0$ this gives
\[
 \big|2\pi\ii k\widehat u(m,k)-\widehat{s\circ a-s}(m,k)\big|
 \le C(|m|+|k|)\epsilon^2 .
\]
We take $m=m_0+jk$ and sum the Fourier coefficients with weights
$\omega_j$ over $-n<j\le n$. The terms from $s\circ a-s$ cancel
except at the two endpoints. For each $M\ge2$, Bessel's inequality
allows us to choose $n\in[M,2M]$ so that both boundary terms are
bounded by $C\epsilon/\sqrt M$. Estimating the tails with
$\|u_x\|_{L^2}\le\epsilon$, we obtain $|D_{m_0,k}(u)|\le C\big(\epsilon M^{-1/2}+\epsilon^2M^2\big).$

For $0<\epsilon<1$, the choice $M=\lceil\epsilon^{-2/5}\rceil$
gives the uniform bound $C\epsilon^{6/5}$ in
Proposition~\ref{prop:obs}.

\smallskip\noindent\textit{The conjugacy for a single map.}
In Section~\ref{sec:iteration} we assume that $\alpha$ is
Diophantine. Let $S_N$ denote Fourier truncation to $|m|+|k|\le N$
and write $X_h=(-h_y,h_x)$. By \eqref{eq:div}, area preservation
allows us to choose a trigonometric polynomial $w$ of mean zero
such that the Hamiltonian vector field $X_w$ satisfies $\|S_N A^{-1}f-X_w\|_1\le CN^3\epsilon^2.$

By \eqref{eq:linear}, the linearized equation for a Hamiltonian
vector field reduces to a scalar equation via the identity $A^{-1}(X_h\circ a-AX_h)=X_{h\circ a-h}.$

To solve $h\circ a-h=w$ up to a small error, we subtract
$D_{m_0,k}(w)$ from $\widehat w(m_0,k)$ on each orbit
with $k\ne0$. By the choice of $w$ in \eqref{eq:w}, $D_{m_0,k}(w)=-\frac{D_{m_0,k}(S_Nu)}{2\pi\ii k}.$

The resulting polynomial $W$ has mean zero and all its obstructions
vanish. We solve $h\circ a-h=W$ by finite summation on each orbit
with $k\ne0$. Only the modes with $k=0$ and $m\ne0$ require the
Diophantine bound \eqref{eq:dio}.

The time-one map of $-X_h$ preserves area. Conjugation by this map
preserves both the zero mean of the perturbation and the absence
of periodic points, so we can apply Proposition~\ref{prop:obs}
at every step. Write $F_0=F$, $F_{j+1}=\Psi_j F_j\Psi_j^{-1}$ and
$\epsilon_j=\|F_j-a\|_1$, where $\Psi_j$ is the change of coordinates
at cutoff $N_j$. After accounting for the Fourier tail, the
obstructions contribute at most $CN_j^3\epsilon_j^{6/5}$ to
\eqref{eq:low}. To see why the exponent $6/5$ suffices, take
$N_{j+1}=N_j^{1+1/p}$. For $p\ge30$ and $\epsilon_j\le N_j^{-p}$,
\[
 N_j^3\epsilon_j^{6/5}\le N_j^{3-6p/5}
 \le N_j^{-p-3}=N_j^{-2}N_{j+1}^{-p}.
\]
The choices in \eqref{eq:scales} give the same gain for the
quadratic error and the Fourier tail. Interpolation with the
higher derivative estimates yields
$\sum_{j\ge0}\|\Psi_j-\Id\|_r<\infty$ for every $r\ge1$, and
$\Psi_j\circ\cdots\circ\Psi_0$ converges in $C^\infty$ to the
conjugacy in Theorem~\ref{thm:single}.

\smallskip\noindent\textit{How commutation excludes periodic points.}
Return to the normalized commuting lifts $F,G$ with both angles
irrational and no smallness assumption. A periodic point of $F$
on $\T^2$ would give $F^nz=z+(m,p)$ for some $z\in\R^2$, $n\ge1$
and $(m,p)\in\Z^2$. Then $K=F^n-(m,p)$ would fix $z$ and commute
with both $G$ and $T(x,y)=(x,y+1)$. We use action functions to
show that $G$ would induce an irrational rotation on a set of
critical values.

For an area-preserving lift $D(z)=Bz+u_D(z)$ with $u_D$ periodic,
write $\overline D(z)=Bz+\langle u_D\rangle$ and choose an action
function $S_D$ satisfying $\dd S_D=D^*(x\,\dd y)-x\,\dd y$.
For commuting lifts $D,E$, Proposition~\ref{prop:constant} in
Section~\ref{sec:constants} shows that the constant $c(D,E)=S_D\circ E+S_E-S_E\circ D-S_D$ depends only on the affine parts $\overline D,\overline E$.
Gal and K\k{e}dra \cite[Theorem~1.4]{GK12} showed that the
cocycle of Ismagilov, Losik and Michor \cite[Section~3]{ILM06}
is a coboundary on the group $\mathcal H$ of Hamiltonian lifts.
Thus we can normalize $S_P$ so that $S_{PQ}=S_P\circ Q+S_Q$
for $P,Q\in\mathcal H$.
We extend this choice by $S_{LP}=S_L\circ P+S_P$ for affine $L$.
For fixed $E$, the cocycle identity then implies that
$P\mapsto S_P\circ E+S_E-S_{PE}$ is a homomorphism from
$\mathcal H$ to $\R$. Since $\mathcal H$ is perfect by Banyaga's theorem
\cite{Banyaga78}, this homomorphism vanishes. It follows that
$c(D,E)=c(\overline D,\overline E)$.

In Section~\ref{sec:action} we apply this identity to $K,G,T$.
Since $\overline K=a^n-(m,p)$ and $\overline G=b$, we obtain
\[
 c(K,G)=\delta\beta,\qquad c(K,T)=\delta,\qquad
 \delta=n\alpha-m\ne0.
\]
Let $Z_K$ be the projection of the fixed point set of $K$ to
$\R\times\T$. Commutation makes $Z_K$ invariant under $G$. Since
$v_K(x,y)=\pi_2K(x,y)-y$ differs from $nx$ by a bounded periodic
function, the closed set $Z_K$ is compact. The function $U=S_K-xv_K$
agrees with $S_K$ at fixed points and has zero differential there.
As $U\circ T=U+\delta$, the function $U/\delta$ induces a smooth map
$\Phi\colon\R\times\T\to\T$ satisfying
\[
 \dd\Phi=0,\qquad \Phi\circ G=\Phi+\beta\quad\text{on }Z_K .
\]
The compact set $\Phi(Z_K)$ contains a dense orbit of the rotation
by $\beta$ and hence equals $\T$. Since every point of $Z_K$ is
critical, this contradicts Sard's theorem and proves
Theorem~\ref{thm:action}(i).

Under the additional hypotheses of Theorem~\ref{thm:action}(ii),
Theorem~\ref{thm:single} now gives $HFH^{-1}=a$ for the normalized
lifts. By \eqref{eq:center} and \eqref{eq:components},
$g_H=HGH^{-1}-b$ has mean zero and satisfies $g_H\circ a=Ag_H$.
Ergodicity of $a$ forces first $(g_H)_1$ and then $(g_H)_2$ to
vanish. Thus $HGH^{-1}=b$. Composing $H$ with the translation in
\eqref{eq:normal-form} gives the conjugacy for the original pair.

$F=a+f$, $G=b+g$ satisfying
\begin{equation}\label{eq:DFS}
 FG=GF,\qquad \langle f\rangle=\langle g\rangle=0,\qquad
 \max\{\|f\|_r,\|g\|_r\}\le\varepsilon
\end{equation}
are simultaneously conjugate to $a,b$ by a smooth area-preserving
diffeomorphism with lift $\Id+h$, where $h$ is periodic.
The auxiliary integer $\sigma$ in that definition can be taken to be
$1$, since it is only required to satisfy $\sigma\le r_0$.

Damjanovi\'c, Fayad and Saprykina proved KAM rigidity when both
angles are Diophantine \cite[Proposition~7]{DFS}. For Liouville $\alpha$,
their counterexample in \cite[Section~1.5]{DFS} leaves $b$ fixed
and perturbs only the second coordinate of $a$. Combining this
example with Theorem~\ref{thm:action}(ii), we obtain the following
characterization.

\begin{corollary}\label{cor:kam}
Let $\alpha$ and $\beta$ be irrational. The action generated by
$a$ and $b$ is KAM-rigid if and only if $\alpha$ is~Diophantine.
\end{corollary}

For commuting orientation-preserving $C^\infty$ circle diffeomorphisms
with rotation numbers $\alpha,\beta$, a sufficient condition for
simultaneous smooth conjugacy to rotations is that there exist
$c,\tau>0$ such that for all $q\in\Z\setminus\{0\}$,
\[
 \max\big\{|\ee^{2\pi\ii q\alpha}-1|,|\ee^{2\pi\ii q\beta}-1|\big\}
 \ge c|q|^{-\tau}.
\]
Under this simultaneous Diophantine condition,
Moser \cite{Moser90} proved the local result, and Fayad and Khanin
\cite[Theorem~1]{FK09} removed the smallness assumption.
If one angle is Diophantine and the other is Liouville,
the inequality holds in either order. By Corollary~\ref{cor:kam},
the action generated by $a,b$ is then KAM-rigid precisely when the
Diophantine angle is $\alpha$.

We prove Corollary~\ref{cor:kam} in Section~\ref{sec:corollary}.
The example for Liouville $\alpha$ also shows that the Diophantine
hypothesis in Theorem~\ref{thm:single} cannot be omitted.

\section{Aperiodicity and cohomological obstructions}\label{sec:obs}

Let $\alpha$ be irrational and let $F=a+f$ be a smooth
diffeomorphism of $\T^2$. Write $f=(u,v)$ and $\epsilon=\|f\|_1$, so that
\[
 F(x,y)=(x+\alpha+u(x,y),\,y+x+v(x,y)).
\]
For $z\in\R^2$ and $\ell\in\Z^2$, periodicity of $f$ implies
$F(z+\ell)=F(z)+A\ell$. Since $A^{-1}\ell\in\Z^2$, we have
$F(F^{-1}z+A^{-1}\ell)=z+\ell$, or equivalently
$F^{-1}(z+\ell)=F^{-1}z+A^{-1}\ell$. By induction, for every $n\in\Z$,
\begin{equation}\label{eq:deck}
 F^n(z+\ell)=F^n(z)+A^n\ell,\qquad
 A^n=\begin{pmatrix}1&0\\ n&1\end{pmatrix}.
\end{equation}

\subsection{Fourier obstructions}

To linearize $H\circ F=a\circ H$, let $X=(X_1,X_2)$ be a smooth
periodic vector field. Since $Da=A$,
\[
 (\Id-tX)\circ(a+tf)-a\circ(\Id-tX)
 =t\big(f-X\circ(a+tf)+AX\big).
\]
The derivative at $t=0$ vanishes if and only if
\begin{equation}\label{eq:cohom}
 L_aX\coloneqq X\circ a-AX=f .
\end{equation}
Consider the first component $X_1\circ a-X_1=u$ of \eqref{eq:cohom}.
Following \cite[Section~3.6.1]{KR01}, we describe the obstructions
to solving this equation at nonzero vertical frequencies.

For any $\xi=(m,k)\in\Z^2$ and $w\in L^1(\T^2)$, we write
\[
 |\xi|=|m|+|k|,\qquad e_\xi(z)=\ee^{2\pi\ii\xi\cdot z},\qquad
 \mathcal F_\xi(w)=\widehat w(\xi)=\int_{\T^2}w e_{-\xi}\,\dd\lambda .
\]
Here and below the $L^p$ norms are taken with respect to $\lambda$,
and $C$ and $C_r$ denote positive constants which may vary from line
to line. The following estimates hold for every integer $r\ge0$
and apply componentwise to vector fields. For $w\in C^r(\T^2)$ and $\xi\ne0$,
\begin{equation}\label{eq:decay}
 |\widehat w(\xi)|\le C_r|\xi|^{-r}\|w\|_r.
\end{equation}
If $w\in C^\infty(\T^2)$ and $\langle w\rangle=0$, then
\begin{equation}\label{eq:synthesis}
 \|w\|_r\le C_r\sum_{\xi\ne0}|\xi|^r|\widehat w(\xi)|.
\end{equation}

Since $e_{(m,k)}\circ a=\ee^{2\pi\ii m\alpha}e_{(m+k,k)}$,
the corresponding map on frequencies is $A^{\mathsf T}(m,k)=(m+k,k)$.
For $k\ne0$ let $(\xi_j)_{j\in\Z}$ be the orbit of $(m_0,k)$ under
$A^{\mathsf T}$, where $m_0\in\mathcal R_k$ and
\begin{equation}\label{eq:orbits}
 \mathcal R_k=\{m\in\Z:-1/2\le m/k<1/2\},\qquad
 \xi_j=(A^{\mathsf T})^j(m_0,k)=(m_j,k),\quad m_j=m_0+jk.
\end{equation}
Each residue class modulo $|k|$ contains exactly one
$m_0\in\mathcal R_k$. Thus \eqref{eq:orbits} lists all $|k|$ orbits
in $\Z\times\{k\}$, with $|m_0|=\min_{j\in\Z}|m_j|$ on each orbit.

Since $m_j-k=m_{j-1}$, we have
$e_{-\xi_j}\circ a^{-1}=\ee^{2\pi\ii m_{j-1}\alpha}e_{-\xi_{j-1}}$.
Thus for $h\in L^1(\T^2)$,
\[
 \mathcal F_{\xi_j}(h\circ a)
 =\int_{\T^2}h\,(e_{-\xi_j}\circ a^{-1})\,\dd\lambda
 =\ee^{2\pi\ii m_{j-1}\alpha}\widehat h(\xi_{j-1}).
\]
For $j\in\Z$ put
\begin{equation}\label{eq:weights}
 \omega_j=\ee^{-2\pi\ii\alpha(jm_0+kj(j-1)/2)}.
\end{equation}
Then $\omega_0=1$, $|\omega_j|=1$ and
$\omega_j\ee^{2\pi\ii m_{j-1}\alpha}=\omega_{j-1}$.
It follows that the Fourier coefficients of the coboundary
$h\circ a-h$ satisfy
\begin{equation}\label{eq:tel}
 \omega_j\mathcal F_{\xi_j}(h\circ a-h)
 =\omega_{j-1}\widehat h(\xi_{j-1})-\omega_j\widehat h(\xi_j).
\end{equation}
Consequently, for any integers $p<q$,
\begin{equation}\label{eq:finite}
 \sum_{p<j\le q}\omega_j\mathcal F_{\xi_j}(h\circ a-h)
 =\omega_p\widehat h(\xi_p)-\omega_q\widehat h(\xi_q).
\end{equation}

For $w\in C^\infty(\T^2)$, put
\begin{equation}\label{eq:dist}
 D_{m_0,k}(w)=\sum_{j\in\Z}\omega_j\widehat w(\xi_j).
\end{equation}
Since $|\xi_j|=|m_0+jk|+|k|\ge (|j|+1/2)|k|$, the series in
\eqref{eq:dist} converges absolutely by \eqref{eq:decay} with $r=2$.
For $h\in C^\infty(\T^2)$, $\omega_j\widehat h(\xi_j)\to0$ as $|j|\to\infty$.
Letting $p\to-\infty$ and $q\to+\infty$ in \eqref{eq:finite}, we obtain
\[
 D_{m_0,k}(h\circ a-h)=0 .
\]
Thus $D_{m_0,k}$ is $a$-invariant and $D_{m_0,k}(e_{\xi_0})=1$.
For zero vertical translation, \eqref{eq:dist} agrees with the
formula in \cite[Theorem~10]{AFU} for the representative $(m_0,k)$.

If \eqref{eq:cohom} admits a smooth solution $X$, then
$D_{m_0,k}(u)=D_{m_0,k}(X_1\circ a-X_1)=0$ for all $k\ne0$ and
$m_0\in\mathcal R_k$. In Section~\ref{sec:linear} we shall use the
following estimate of $D_{m_0,k}(u)$.

\begin{proposition}\label{prop:obs}
There exist $0<\eta\le1/4$ and $C>0$ with the following property.
Let $F=a+f$ be a smooth area-preserving diffeomorphism of $\T^2$
without periodic points. If $\langle f\rangle=0$ and
$\epsilon=\|f\|_1<\eta$, then
\begin{equation}\label{eq:obs}
 \sup_{k\ne0}\ \max_{m_0\in\mathcal R_k}
 |D_{m_0,k}(u)|\le C\epsilon^{6/5}.
\end{equation}
\end{proposition}

\subsection{The twist condition and an invariant direction}\label{sec:twist}

For $k\ne0$ we have $\widehat{u_y}(\xi_j)=2\pi\ii k\widehat u(\xi_j)$,
and hence
\[
 D_{m_0,k}(u_y)=2\pi\ii kD_{m_0,k}(u).
\]
Under the assumptions of Proposition~\ref{prop:obs}, we prove
in Lemma~\ref{lem:slope} that $DF$ admits an invariant line field
$\R(s(z),1)$ such that
\[
 u_y=s\circ F-s+R,\qquad \|R\|_{L^1}\le C\epsilon^2.
\]
The line at $z$ will be the limit of $DF^n(F^{-n}z)\R(1,0)$
as $n\to\infty$. Write $\pi_1,\pi_2$ for the coordinate projections.
To compare the slopes $dx/dy$ of these lines, we must first show
that $\partial_x(\pi_2 F^n)$ never vanishes for $n\ge1$.
For this we use the horizontal rotation set of $F$.

For $n\ge1$ the mean horizontal displacement
\[
 d_n(z)=\frac{\pi_1 F^n(z)-\pi_1 z}{n}
       =\alpha+\frac1n\sum_{i=0}^{n-1}u(F^iz)
\]
is periodic by \eqref{eq:deck}. The horizontal rotation set of
the lift $F$ is
\[
 \rho_x(F)=\{\rho\in\R:d_{n_j}(z_j)\to\rho
 \text{ for some } z_j\in\T^2,\ n_j\to\infty\}.
\]
Since $|d_n(z)|\le|\alpha|+\|u\|_0$ for all $z\in\T^2$ and $n\ge1$,
$\rho_x(F)$ is nonempty and bounded.

To use the coordinates of \cite{AZ,AZLA}, let $P(x,y)=(y,x)$
and put $\widetilde h=PFP^{-1}$.
By \eqref{eq:deck},
\[
 \widetilde h(z+(1,0))=\widetilde h(z)+(1,0),\qquad
 \widetilde h(z+(0,1))=\widetilde h(z)+(1,1).
\]
Thus $\widetilde h$ induces a homeomorphism $h$ of $\T\times\R$
homotopic to the identity. Let $[\rho^-,\rho^+]$ be the interval
in \cite[Theorem~6]{AZ}, where $k=1$ in the present case.
For any $n\ge1$ and $z\in\R^2$ we have
\[
 \frac{\pi_2\widetilde h^n(Pz)-\pi_2(Pz)}{n}
 =\frac{\pi_1F^n(z)-\pi_1z}{n}=d_n(z).
\]
Hence the vertical rotation set of $h$ coincides with $\rho_x(F)$.
By \cite[Section~3.8]{AZ},
\[
 \rho^-=\inf\rho_x(F),\qquad \rho^+=\sup\rho_x(F).
\]

In Lemmas~\ref{lem:twist} and~\ref{lem:slope} we assume that $F$ preserves area,
$\langle f\rangle=0$ and $F$ has no periodic points.

\begin{lemma}\label{lem:twist}
We have $\rho_x(F)=\{\alpha\}$. If, in addition, $\epsilon<1/4$,
then for every $n\ge1$,
\begin{equation}\label{eq:twist}
 \partial_x(\pi_2 F^n)>0,\qquad \partial_x(\pi_2 F^{-n})<0 .
\end{equation}
\end{lemma}

\begin{proof}
Since $F$ preserves $\lambda$ and $\langle u\rangle=0$,
\[
 \int_{\T^2}d_n\,\dd\lambda
 =\alpha+\frac1n\sum_{i=0}^{n-1}\int_{\T^2}u\circ F^i\,\dd\lambda
 =\alpha .
\]
By continuity of $d_n$ and connectedness of $\T^2$, there exists
$z_n\in\T^2$ with $d_n(z_n)=\alpha$. Hence \mbox{$\alpha\in\rho_x(F)$}.
If $\rho^-<\rho^+$, choose $r\in(\rho^-,\rho^+)\cap\mathbb Q$.
By \cite[Theorem~6]{AZ}, the torus map induced by $\widetilde h$
has a periodic orbit with vertical rotation number $r$. Since
$\widetilde h=PFP^{-1}$, this contradicts the assumption that $F$
has no periodic points. Therefore
\begin{equation}\label{eq:rotation}
 \rho_x(F)=\{\alpha\}.
\end{equation}

Now assume that $\epsilon<1/4$. Since $F$ preserves area, so does
the torus map induced by $\widetilde h$. By \eqref{eq:rotation},
the vertical rotation set of $h$ is $\{\alpha\}$. Moreover,
\[
 \partial_2(\pi_1\widetilde h)(y,x)
 =\partial_x(\pi_2F)(x,y)=1+v_x(x,y)\ge1-\epsilon>0 .
\]
By \cite[Section~1.1 and Corollary~B]{AZLA}, for every $n\ne0$
the image of each vertical line under $\widetilde h^n$ projects
injectively onto the first coordinate. Since
$\pi_1\widetilde h^n(y,x)=\pi_2F^n(x,y)$, the map
$x\mapsto\pi_2F^n(x,y)$ is injective for each fixed $y$. By \eqref{eq:deck},
$\pi_2 F^n(x+1,y)-\pi_2 F^n(x,y)=n$. For $n\ge1$ the map is therefore
strictly increasing by continuity, and $\partial_x(\pi_2 F^n)\ge0$.

Since $F$ preserves area and has degree one, $\det DF^n=1$.
Writing $DF^n(F^{-n}z)=(b_{ij})$, we have
\[
 DF^{-n}(z)=\big(DF^n(F^{-n}z)\big)^{-1}
 =\begin{pmatrix}b_{22}&-b_{12}\\-b_{21}&b_{11}\end{pmatrix}.
\]
In particular, the $(2,1)$ entry satisfies
\begin{equation}\label{eq:inverse-twist}
 \partial_x(\pi_2 F^{-n})=-\partial_x(\pi_2 F^n)\circ F^{-n}.
\end{equation}
For $n=1$ this implies $\partial_x(\pi_2 F^{-1})<0$. Suppose that
$\partial_x(\pi_2 F^n)(z)=0$ for some $n\ge2$. Then
$DF^n(z)e_1=c e_1$ with $e_1=(1,0)$ and $c\ne0$. By the chain rule,
\[
 \begin{aligned}
 \partial_x(\pi_2 F^{n+1})(z)&=c\,\partial_x(\pi_2 F)(F^nz)<0
     &&\text{if }c<0,\\
 \partial_x(\pi_2 F^{n-1})(z)&=c\,\partial_x(\pi_2 F^{-1})(F^nz)<0
     &&\text{if }c>0.
 \end{aligned}
\]
Either inequality contradicts $\partial_x(\pi_2 F^j)\ge0$ for $j\ge1$.
Thus
$\partial_x(\pi_2 F^n)>0$, and \eqref{eq:inverse-twist} proves
the assertion for the inverse iterates.
\end{proof}

By \eqref{eq:twist}, the lines $DF^n(F^{-n}z)\R(1,0)$ have
finite slopes $dx/dy$ for $n\ne0$. We compare these slopes
at $z$, following the construction of invariant subspaces in
\cite[proof of Theorem~1]{BM}.

\begin{lemma}\label{lem:slope}
There exist $0<\eta\le1/4$ and $C>0$ such that, whenever
$\epsilon=\|f\|_1<\eta$, there is a bounded measurable function
$s\colon\T^2\to\R$ satisfying
\begin{equation}\label{eq:direction}
 DF(z)\,\R(s(z),1)=\R(s(Fz),1)\quad\text{for every }z\in\T^2 .
\end{equation}
Moreover, $s$ satisfies
\begin{equation}\label{eq:slope}
 \|s\|_{L^2}\le C\epsilon,\qquad
 \|u_y-(s\circ F-s)\|_{L^1}\le C\epsilon^2.
\end{equation}
\end{lemma}

\begin{proof}
For $e_1=(1,0)$ and $n\ne0$ define
\begin{equation}\label{eq:slopes}
 V_n(z)=DF^n(F^{-n}z)e_1,\qquad
 s_n(z)=\frac{\pi_1 V_n(z)}{\pi_2 V_n(z)}.
\end{equation}
By \eqref{eq:twist}, $n\,\pi_2 V_n(z)>0$. For $n\ge1$ and $j\ne0$,
we have
\[
 DF^{-n}(z)V_j(z)=DF^{j-n}(F^{-j}z)e_1 .
\]
As $\det DF^{-n}(z)=1$ and $DF^{-n}(z)V_n(z)=e_1$, we have
\[
 \det(V_n(z),V_j(z))=\det(e_1,DF^{j-n}(F^{-j}z)e_1)
 =\pi_2 DF^{j-n}(F^{-j}z)e_1 .
\]
For $n,\ell\ge1$ it follows from \eqref{eq:twist} that
\begin{align*}
 \det(V_n(z),V_{n+1}(z))
 &=\pi_2 DF(F^{-n-1}z)e_1>0,\\
 \det(V_n(z),V_{-\ell}(z))
 &=\pi_2 DF^{-n-\ell}(F^\ell z)e_1<0.
\end{align*}
On the other hand, $V_n=(\pi_2V_n)(s_n,1)$, and hence
\[
 \det(V_n,V_j)=(\pi_2V_n)(\pi_2V_j)
 \begin{vmatrix}s_n&s_j\\1&1\end{vmatrix}
 =(\pi_2V_n)(\pi_2V_j)(s_n-s_j).
\]
Since $\pi_2V_{-\ell}<0<\pi_2V_n$, we have
$s_n>s_{n+1}$ and $s_n>s_{-\ell}$. Thus $(s_n(z))_{n\ge1}$ is decreasing
and bounded below. For every $\ell\ge1$ we have
\[
 s_{-\ell}(z)\le s(z)\coloneqq\lim_{n\to\infty}s_n(z)\le s_\ell(z).
\]
As a pointwise limit of continuous functions, $s$ is measurable.
For each fixed $\ell$, $DF^{\pm\ell}\to A^{\pm\ell}$ uniformly
as $\epsilon\to0$, by the chain rule. Since
$A^{\pm \ell}e_1=(1,\pm \ell)$, we have $s_{\pm \ell}\to\pm1/\ell$
uniformly by \eqref{eq:slopes}. Taking $\ell=8$, we can thus choose
$\eta\in(0,1/4]$ so that $\epsilon<\eta$ implies
\begin{equation}\label{eq:slope-small}
 \sup_{z\in\T^2}|s(z)|\le\max\{\|s_8\|_0,\|s_{-8}\|_0\}\le1/4 .
\end{equation}

By \eqref{eq:slopes}, $DF(z)V_n(z)=V_{n+1}(Fz)$ for $n\ge1$, whence
\[
 DF(z)\,\R(s_n(z),1)=\R(s_{n+1}(Fz),1).
\]
The invertibility of $DF(z)$ allows us to pass to the limit
as $n\to\infty$ in this identity, proving \eqref{eq:direction}.
In coordinates, with $s_F=s\circ F$,
\[
 DF\begin{pmatrix}s\\1\end{pmatrix}
 =\begin{pmatrix}(1+u_x)s+u_y\\(1+v_x)s+1+v_y\end{pmatrix}
 =\big((1+v_x)s+1+v_y\big)\begin{pmatrix}s_F\\1\end{pmatrix}.
\]
Comparing the first coordinates, we have
\begin{equation}\label{eq:riccati}
 s_F-s=u_y+u_xs-v_ys_F-(1+v_x)ss_F.
\end{equation}

Let $S=\|s\|_{L^2}$. By the $F$-invariance of $\lambda$ we have
$\|s_F\|_{L^2}=S$ and $\langle s_F-s\rangle=0$.
Since $\langle u_y\rangle=0$ by periodicity, it follows from
\eqref{eq:riccati} that
\begin{equation}\label{eq:mixed}
 |\langle ss_F\rangle|
 =|\langle u_xs-v_ys_F-v_xss_F\rangle|
 \le 2\epsilon S+\epsilon S^2 ,
\end{equation}
where we used $\|ss_F\|_{L^1}\le\|s\|_{L^2}\|s_F\|_{L^2}=S^2$.

On the other hand, by \eqref{eq:slope-small}, $S\le1/4$ and
$\|ss_F\|_{L^2}\le\|s\|_{L^\infty}\|s_F\|_{L^2}\le S/4$.
It follows from \eqref{eq:riccati} and $\epsilon<\eta\le1/4$ that
\[
 \|s_F-s\|_{L^2}
 \le\epsilon+2\epsilon S+(1+\epsilon)\|ss_F\|_{L^2}
 \le\tfrac32\epsilon+\tfrac5{16}S\le 2\epsilon+\tfrac12 S .
\]
Hence $\tfrac12\|s_F-s\|_{L^2}^2\le4\epsilon^2+\tfrac14 S^2$.
As $\|s_F\|_{L^2}=\|s\|_{L^2}=S$, we have by \eqref{eq:mixed}
\[
 S^2 =\langle ss_F\rangle+\tfrac12\|s_F-s\|_{L^2}^2
 \le 2\epsilon S+4\epsilon^2+(\epsilon+\tfrac14)S^2
 \le 8\epsilon^2+\tfrac34 S^2 ,
\]
where the last inequality follows from $2\epsilon S\le4\epsilon^2+S^2/4$
and $\epsilon\le1/4$.
Thus $S^2\le32\epsilon^2$. Using \eqref{eq:riccati} and
$\|ss_F\|_{L^1}\le S^2$ again, we have
\[
 \|u_y-(s_F-s)\|_{L^1}
 \le 2\epsilon S+(1+\epsilon)S^2\le C\epsilon^2 .\qedhere
\]
\end{proof}

\subsection{Estimates of the Fourier obstructions}

For $s$ as in Lemma~\ref{lem:slope}, we have
\[
 u_y-(s\circ a-s)=u_y-(s\circ F-s)+(s\circ F-s\circ a).
\]
By \eqref{eq:slope}, $\|u_y-(s\circ F-s)\|_{L^1}\le C\epsilon^2$.
To apply the following lemma with $B=C\epsilon^2$, it therefore
suffices to prove that
$|\mathcal F_\xi(s\circ F-s\circ a)|\le C|\xi|\epsilon^2$
for $\xi=(m,k)$ with $k\ne0$.

\begin{lemma}\label{lem:fourier}
Let $u\in C^\infty(\T^2)$, $s\in L^2(\T^2)$ and $B\ge0$.
Suppose that for all $\xi=(m,k)\in\Z^2$ with~$k\ne0$,
\begin{equation}\label{eq:weak}
 2\pi\ii k\,\widehat u(\xi)
 =\mathcal F_\xi(s\circ a-s)+E_\xi,\qquad |E_\xi|\le B|\xi|.
\end{equation}
Then for any $k\ne0$, $m_0\in\mathcal R_k$ and integer $M\ge2$,
\begin{equation}\label{eq:orbit-balance}
 |D_{m_0,k}(u)|
 \le C\left(\frac{\|s\|_{L^2}+\|u_x\|_{L^2}}{|k|\sqrt M}
              +BM^2\right),
\end{equation}
where $C$ is an absolute constant.
\end{lemma}

\begin{proof}
Fix $k$, $m_0$ and $M$ as in the statement. Since $k\ne0$,
the frequencies $\xi_{\pm\ell}$, $M\le\ell\le2M$, are
distinct. By Bessel's inequality,
\[
 \sum_{\ell=M}^{2M}
 \big(|\widehat s(\xi_{-\ell})|^2+|\widehat s(\xi_\ell)|^2\big)
 \le\|s\|_{L^2}^2 .
\]
Hence there exists an integer $n\in[M,2M]$ such that
\[
 |\widehat s(\xi_{-n})|^2+|\widehat s(\xi_n)|^2
 \le\frac{\|s\|_{L^2}^2}{M+1},
\]
which implies, by the Cauchy--Schwarz inequality,
\begin{equation}\label{eq:endpoints}
 |\widehat s(\xi_{-n})|+|\widehat s(\xi_n)|
 \le\left(\frac{2}{M+1}\right)^{1/2}\|s\|_{L^2}.
\end{equation}
By \eqref{eq:weak} and \eqref{eq:finite} with $h=s$, $p=-n$ and $q=n$,
\begin{equation}\label{eq:window}
 2\pi\ii k\sum_{-n<j\le n}\omega_j\widehat u(\xi_j)
 =\omega_{-n}\widehat s(\xi_{-n})-\omega_n\widehat s(\xi_n)
  +\sum_{-n<j\le n}\omega_j E_{\xi_j}.
\end{equation}
Since $|m_0|\le |k|/2$, for $-n<j\le n$ we have
$|\xi_j|=|m_0+jk|+|k|\le(n+3/2)|k|$. It follows from
\eqref{eq:weak} and $n\le2M$ that
\begin{equation}\label{eq:sum-errors}
 \sum_{-n<j\le n}|E_{\xi_j}|
 \le B\sum_{-n<j\le n}|\xi_j|
 \le 2nB(n+3/2)|k|\le CBM^2|k| .
\end{equation}
Since $|\omega_j|=1$, by \eqref{eq:endpoints}--\eqref{eq:sum-errors},
\begin{equation}\label{eq:segment}
 \left|\sum_{-n<j\le n}\omega_j\widehat u(\xi_j)\right|
 \le\frac{1}{2\pi|k|}\left(\sqrt{\frac{2}{M+1}}\|s\|_{L^2}
                              +CBM^2|k|\right)
 \le C\left(\frac{\|s\|_{L^2}}{|k|\sqrt M}+BM^2\right).
\end{equation}
For $j\le -n$ or $j>n$ we have $|j|\ge M$. Thus by \eqref{eq:dist},
\[
 \left|D_{m_0,k}(u)-\sum_{-n<j\le n}\omega_j\widehat u(\xi_j)\right|
 \le\sum_{|j|\ge M}|\widehat u(\xi_j)|.
\]

For $|j|\ge M$ we have $|m_j|\ge (|j|-1/2)|k|\ge |jk|/2$,
whence
\[
 \sum_{|j|\ge M}\frac1{m_j^2}
 \le\frac8{|k|^2}\sum_{j\ge M}\frac1{j^2}
 \le\frac8{|k|^2(M-1)} .
\]
Using $2\pi\ii m_j\widehat u(\xi_j)=\widehat{u_x}(\xi_j)$ and
the Cauchy--Schwarz and Bessel inequalities, we obtain
\begin{equation}\label{eq:orbit-tail}
 \sum_{|j|\ge M}|\widehat u(\xi_j)|
 \le\frac1{2\pi}
 \left(\sum_{|j|\ge M}|\widehat{u_x}(\xi_j)|^2\right)^{1/2}
 \left(\sum_{|j|\ge M}\frac1{m_j^2}\right)^{1/2}
 \le\frac{C\|u_x\|_{L^2}}{|k|\sqrt M}.
\end{equation}
Combining \eqref{eq:segment} and \eqref{eq:orbit-tail} proves
\eqref{eq:orbit-balance}.
\end{proof}

\begin{proof}[Proof of Proposition~\ref{prop:obs}]
Let $\eta$ and $s$ be as in Lemma~\ref{lem:slope} and put
$R=u_y-(s\circ F-s)$. Fix $\xi=(m,k)$ with $k\ne0$.
Since $a^{-1}F$ preserves $\lambda$, the change of variables
$w=a^{-1}Fz=z+A^{-1}f(z)$ yields
\[
 \mathcal F_\xi(s\circ a)
 =\int_{\T^2}s(aw)e_{-\xi}(w)\,\dd\lambda(w)
 =\int_{\T^2}s(Fz)e_{-\xi}(z+A^{-1}f(z))\,\dd\lambda(z).
\]
As $u_y=s\circ F-s+R$ and
$\widehat{u_y}(\xi)=2\pi\ii k\widehat u(\xi)$, we have
\begin{align*}
 E_\xi&\coloneqq 2\pi\ii k\widehat u(\xi)-\mathcal F_\xi(s\circ a-s)\\
 &=\widehat R(\xi)+\mathcal F_\xi(s\circ F-s\circ a)\\
 &=\widehat R(\xi)+\int_{\T^2}s(Fz)e_{-\xi}(z)
       \big(1-e_{-\xi}(A^{-1}f(z))\big)\,\dd\lambda(z).
\end{align*}
By the $F$-invariance of $\lambda$ and \eqref{eq:slope},
$\|s\circ F\|_{L^2}=\|s\|_{L^2}\le C\epsilon$ and
$\|R\|_{L^1}\le C\epsilon^2$. Also,
\[
 \|\xi\cdot A^{-1}f\|_{L^2}=\|mu+k(v-u)\|_{L^2}
 \le (|m|+2|k|)\epsilon.
\]
Using $|1-\ee^{\ii t}|\le |t|$ and the Cauchy--Schwarz inequality,
we obtain
\[
 |E_\xi|
 \le \|R\|_{L^1}
   +2\pi\|s\circ F\|_{L^2}\|\xi\cdot A^{-1}f\|_{L^2}
 \le C(1+|m|+2|k|)\epsilon^2
 \le C|\xi|\epsilon^2 ,
\]
where $|\xi|\ge1$ as $k\ne0$.
Thus \eqref{eq:weak} holds with $B=C\epsilon^2$.
As $\|u_x\|_{L^2}\le\epsilon$, it follows from
\eqref{eq:orbit-balance} that for every integer $M\ge2$,
\[
 |D_{m_0,k}(u)|
 \le C\left(\frac{\epsilon}{|k|\sqrt M}+\epsilon^2M^2\right)
 \le C\big(\epsilon M^{-1/2}+\epsilon^2M^2\big).
\]
If $\epsilon=0$, then $u=0$ and \eqref{eq:obs} holds.
For $\epsilon>0$, $\epsilon x^{-1/2}=\epsilon^2x^2$ when
$x=\epsilon^{-2/5}$. Let $M=\lceil\epsilon^{-2/5}\rceil$.
Since $\epsilon<1$, we have
$M\ge2$ and $\epsilon^{-2/5}\le M\le2\epsilon^{-2/5}$, whence
\[
 \epsilon M^{-1/2}\le\epsilon^{6/5},\qquad
 \epsilon^2M^2\le4\epsilon^{6/5},
\]
which proves \eqref{eq:obs} uniformly in $k$ and $m_0$.
\end{proof}

\begin{remark}
Consider the area-preserving map $F_t=a\circ P_t$, where
$P_t(x,y)=(x+t\sin 2\pi y,y)$. Explicitly,
\begin{equation}\label{eq:shear}
 F_t(x,y)=(x+\alpha+t\sin 2\pi y,\,y+x+t\sin 2\pi y).
\end{equation}
Then $\langle F_t-a\rangle=0$ and $F_t\to a$ in $C^\infty$ as $t\to0$.
Proposition~\ref{prop:obs} implies that $F_t$ has periodic points
for all sufficiently small $t\ne0$. Indeed, in \eqref{eq:shear} we have
$u=t\sin 2\pi y$, and hence
\[
 D_{0,1}(u)=\sum_{j\in\Z}\omega_j\widehat u(j,1)
 =\widehat u(0,1)=\frac{t}{2\ii}.
\]
If $F_t$ had no periodic points, \eqref{eq:obs} would imply
$|t|/2\le C\|F_t-a\|_1^{6/5}\le C'|t|^{6/5}$, which is impossible
for sufficiently small $t\ne0$.

In fact, $F_t$ has periodic points for every $t\ne0$.
In the coordinates $(y,x)$, \eqref{eq:shear} reads
\[
 (y,x)\longmapsto(y+x+t\sin 2\pi y,\,x+\alpha+t\sin 2\pi y).
\]
For any amplitude $t\ne0$ and irrational drift $\alpha$,
\cite[Theorem~1(2)]{AZstandard} asserts that
\[
 \inf\rho_x(F_t)<\alpha<\sup\rho_x(F_t),
\]
where $\rho_x(F_t)$ denotes the horizontal rotation set
(see Section~\ref{sec:twist}). By \cite[Theorem~6]{AZ}, each rational
$r$ with $\inf\rho_x(F_t)<r<\sup\rho_x(F_t)$ is the horizontal rotation
number of a periodic orbit.
\end{remark}

\section{Smooth conjugacy to the skew shift}\label{sec:iteration}

We now assume that $\alpha$ satisfies \eqref{eq:dio} with constants
$\gamma,\tau>0$. Let $\eta$ be as in Proposition~\ref{prop:obs}.
In Sections~\ref{sec:linear} and~\ref{sec:hamiltonian} we consider a smooth area-preserving
diffeomorphism $F=a+f$ of $\T^2$ without periodic points, with
\[
 f=(u,v),\qquad \langle f\rangle=0,\qquad
 \epsilon=\|f\|_1<\eta.
\]

Denote by $I$ the identity matrix and by $\|\cdot\|_{\mathrm{op}}$
the Euclidean operator norm. For $B=(b_{ij})$ let
$\|B\|_r=\max_{i,j}\|b_{ij}\|_r$. Unless otherwise stated,
$C=C(\gamma,\tau)$ and $C_r=C_r(\gamma,\tau)$ are independent of
$F$ and $N$ in these two subsections.

\subsection{The linearized conjugacy equation}\label{sec:linear}

For any $h\in C^\infty(\T^2)$, let $X_h=(-h_y,h_x)$.
Since the flow of $X_h$ preserves area, we seek an approximate
solution of \eqref{eq:cohom} of the form $X=X_h$.
By the chain rule we have
\[
 X_{h\circ a}=(-h_y\circ a,(h_x+h_y)\circ a)=A^{-1}(X_h\circ a),
\]
which implies
\begin{equation}\label{eq:linear}
 A^{-1}L_aX_h=X_{h\circ a}-X_h=X_{h\circ a-h}.
\end{equation}
Let $\tilde f=A^{-1}f=(u,v-u)$. Then $L_aX_h=f$ if and only if
$X_{h\circ a-h}=\tilde f$. In particular, an exact solution of this
form would imply $\diver\tilde f=0$ since $\diver X_{h\circ a-h}=0$.
On the other hand, by area preservation of $a^{-1}F=\Id+\tilde f$,
we have
\[
 1=\det D(a^{-1}F)=\det(I+D\tilde f)
  =1+\diver\tilde f+\det D\tilde f .
\]
This together with $\|D\tilde f\|_0\le2\epsilon$ implies
\begin{equation}\label{eq:div}
 \diver\tilde f=-\det D\tilde f,\qquad
 \|\diver\tilde f\|_0\le C\epsilon^2 .
\end{equation}

For $N\ge2$ and a smooth function or vector field $w$, let
\[
 S_Nw=\sum_{|\xi|\le N}\widehat w(\xi)e_\xi .
\]
In the proof of Lemma~\ref{lem:linear} we shall use \eqref{eq:div}
to find a trigonometric polynomial $w$ of mean zero such that
$S_Nw=w$ and $\|S_N\tilde f-X_w\|_1\le CN^3\epsilon^2$.
If $h\circ a-h=w$ for some smooth $h$, then $L_aX_h=AX_w$
by \eqref{eq:linear}. In this case \eqref{eq:finite} and
\eqref{eq:dist} imply that $D_{m_0,k}(w)=0$ for every $k\ne0$ and
$m_0\in\mathcal R_k$.

For any trigonometric polynomial $w$, we put
\begin{equation}\label{eq:projection}
 \Pi w=\sum_{k\ne0}\ \sum_{m_0\in\mathcal R_k}
             D_{m_0,k}(w)e_{(m_0,k)} .
\end{equation}
Only the finitely many orbits meeting the Fourier support of $w$
can contribute to \eqref{eq:projection}.
On each orbit \eqref{eq:orbits} we have
\[
 \widehat{\Pi w}(\xi_j)=
 \begin{cases}
 D_{m_0,k}(w),&j=0,\\
 0,&j\ne0 .
 \end{cases}
\]
Since $\omega_0=1$, we have $D_{m_0,k}(\Pi w)=D_{m_0,k}(w)$
by \eqref{eq:dist}. Thus for every $k\ne0$ and $m_0\in\mathcal R_k$,
\begin{equation}\label{eq:vanishing}
 \Pi^2w=\Pi w,\qquad D_{m_0,k}(w-\Pi w)=0.
\end{equation}
If $S_Nw=w$, then $S_N\Pi w=\Pi w$. Indeed, for $|\xi_0|>N$
we have $|\xi_j|\ge|\xi_0|>N$ for every $j\in\Z$, and hence
$D_{m_0,k}(w)=0$ in \eqref{eq:projection}.

\begin{lemma}\label{lem:linear}
Let $\nu=\lceil\tau\rceil+4$. For any $N\ge2$, there exists a real
trigonometric polynomial $h$ with $\langle h\rangle=0$ and $S_Nh=h$
such that $X=X_h$ satisfies
\begin{equation}\label{eq:linerror}
 \|f-L_aX\|_1\le CN^3\epsilon^{6/5}+C_rN^{4-r}\|f\|_r
\end{equation}
for every integer $r\ge4$. Moreover, for every integer $r\ge1$,
\begin{equation}\label{eq:X}
 \|X\|_r\le C_rN^\nu\|f\|_r,\qquad
 \|X\|_2\le CN^{\nu+1}\epsilon.
\end{equation}
\end{lemma}

\begin{proof}
\textit{Step 1. Hamiltonian approximation.}\quad
For $\xi=(m,k)$ we have
$\mathcal F_\xi(X_w)=2\pi\ii(-k,m)\widehat w(\xi)$.
To use \eqref{eq:obs}, we choose $w$ so that
$-2\pi\ii k\,\widehat w(\xi)=\widehat u(\xi)$ for $|\xi|\le N$
and $k\ne0$. More precisely, let
\begin{equation}\label{eq:w}
 \widehat w(\xi)=
 \begin{cases}
 -\dfrac{\widehat u(\xi)}{2\pi\ii k}, & 0<|\xi|\le N,\ k\ne0,\\[6pt]
 \dfrac{\mathcal F_{\xi}(v-u)}{2\pi\ii m}, & 0<|\xi|\le N,\ k=0,\\[6pt]
 0, & \xi=0\ \text{or}\ |\xi|>N.
 \end{cases}
\end{equation}
For $0<|\xi|\le N$, let
$(\Delta_1,\Delta_2)=\mathcal F_\xi(\tilde f-X_w)$.
By \eqref{eq:w}, $\Delta_1=0$ for $k\ne0$ and $\Delta_2=0$ for $k=0$.
As $\diver X_w=0$, we have
\[
 2\pi\ii(m\Delta_1+k\Delta_2)=\mathcal F_\xi(\diver\tilde f).
\]
It follows that
\[
 \mathcal F_\xi(\tilde f-X_w)
 =\frac{\mathcal F_\xi(\diver\tilde f)}{2\pi\ii}
 \begin{cases}
 (0,1/k),&k\ne0,\\
 (1/m,0),&k=0,
 \end{cases}
\]
which implies $|\mathcal F_\xi(\tilde f-X_w)|\le C\epsilon^2$
by \eqref{eq:div}.

Since $\langle f\rangle=0$ and $\langle X_w\rangle=0$,
we have $\langle S_N\tilde f-X_w\rangle=\langle f-S_Nf\rangle=0$.
There are $4\ell$ frequencies with $|\xi|=\ell$ for each integer
$\ell\ge1$. Counting these frequencies in \eqref{eq:synthesis}
and using \eqref{eq:decay} for $|\xi|>N$, we obtain for $r\ge4$
\begin{align*}
 \|S_N\tilde f-X_w\|_1
 &\le C\epsilon^2\sum_{0<|\xi|\le N}|\xi|
 \le C\epsilon^2\sum_{1\le \ell\le N}\ell^2\le CN^3\epsilon^2,\\
 \|f-S_Nf\|_1
 &\le C\sum_{|\xi|>N}|\xi|\,|\widehat f(\xi)|
 \le C_r\|f\|_r\sum_{\ell>N}\ell^{2-r}
 \le C_rN^{3-r}\|f\|_r .
\end{align*}
Since $f-AX_w=(f-S_Nf)+A(S_N\tilde f-X_w)$, we obtain
\begin{equation}\label{eq:ham}
 \|f-AX_w\|_1\le CN^3\epsilon^2+C_r N^{3-r}\|f\|_r .
\end{equation}

\smallskip\noindent\textit{Step 2. Removal of the obstructions.}\quad
Put $W=w-\Pi w$. By \eqref{eq:projection}, \eqref{eq:vanishing}
and \eqref{eq:w}, $S_NW=W$, $\widehat W(0,0)=0$ and
$D_{m_0,k}(W)=0$ for every $k\ne0$ and $m_0\in\mathcal R_k$.
Suppose that $h\in C^\infty(\T^2)$ satisfies
\begin{equation}\label{eq:scalar}
 h\circ a-h=W .
\end{equation}
Then by \eqref{eq:linear} we have $L_aX_h=A(X_w-X_{\Pi w})$, that is,
\begin{equation}\label{eq:split}
 f-L_aX_h=(f-AX_w)+AX_{\Pi w}.
\end{equation}
To prove \eqref{eq:linerror} for such an $h$, it suffices by
\eqref{eq:ham} to estimate $\|X_{\Pi w}\|_1$.

For any $k\ne0$ and $m_0\in\mathcal R_k$ we have
$-2\pi\ii k\,\widehat w(\xi_j)=\widehat{S_Nu}(\xi_j)$ for all
$j\in\Z$ by \eqref{eq:w}. It follows from \eqref{eq:dist} that
\begin{equation}\label{eq:pot-obs}
 D_{m_0,k}(w)=-\frac{D_{m_0,k}(S_Nu)}{2\pi\ii k}
 =-\frac{D_{m_0,k}(u)-D_{m_0,k}(u-S_Nu)}{2\pi\ii k}.
\end{equation}
For each integer $\ell>N$, there are at most two integers $j$
such that $|\xi_j|=\ell$, since $m_0+jk=\pm(\ell-|k|)$ and $k\ne0$.
Thus for $r\ge4$, by \eqref{eq:dist} and \eqref{eq:decay},
\begin{equation}\label{eq:tail}
 \begin{aligned}
 |D_{m_0,k}(u-S_Nu)|
 &\le\sum_{|\xi_j|>N}|\widehat u(\xi_j)|
 \le C_r\|f\|_r\sum_{|\xi_j|>N}|\xi_j|^{-r}\\
 &\le C_r\|f\|_r\sum_{\ell>N}\ell^{-r}
 \le C_rN^{1-r}\|f\|_r .
 \end{aligned}
\end{equation}
It follows from \eqref{eq:pot-obs}, \eqref{eq:obs} and
\eqref{eq:tail} that
\[
 2\pi|k|\,|D_{m_0,k}(w)|
 \le C\epsilon^{6/5}+C_rN^{1-r}\|f\|_r .
\]
Since $X_{e_{\xi_0}}=2\pi\ii(-k,m_0)e_{\xi_0}$ and
$|\xi_0|\le 3|k|/2$ by \eqref{eq:orbits}, we have
$\|X_{e_{\xi_0}}\|_1\le C|\xi_0|^2\le C|k|^2$. Hence
\[
 \|D_{m_0,k}(w)X_{e_{\xi_0}}\|_1
 \le C|k|^2|D_{m_0,k}(w)|
 \le |k|\big(C\epsilon^{6/5}+C_rN^{1-r}\|f\|_r\big).
\]
Using $S_N\Pi w=\Pi w$ and $\#\mathcal R_k=|k|$ in
\eqref{eq:projection}, we obtain
\begin{equation}\label{eq:obs-field}
 \|X_{\Pi w}\|_1
 \le \sum_{0<|k|\le N}|k|^2
          \big(C\epsilon^{6/5}+C_rN^{1-r}\|f\|_r\big)
 \le CN^3\epsilon^{6/5}+C_r N^{4-r}\|f\|_r .
\end{equation}

\smallskip\noindent\textit{Step 3. Solution of the scalar equation.}\quad
Fix $k\ne0$ and $m_0\in\mathcal R_k$.
Following \cite[(3.18)--(3.19)]{KR01} and \cite[Theorem~10]{AFU},
we define $\widehat h(\xi_j)$ for each $j\in\Z$ by
\[
 \omega_j\widehat h(\xi_j)
 =\sum_{i>j}\omega_i\widehat W(\xi_i)
 =-\sum_{i\le j}\omega_i\widehat W(\xi_i),
\]
where the last equality follows from $D_{m_0,k}(W)=0$.
Then
\[
 \omega_{j-1}\widehat h(\xi_{j-1})-\omega_j\widehat h(\xi_j)
 =\sum_{i\ge j}\omega_i\widehat W(\xi_i)
  -\sum_{i>j}\omega_i\widehat W(\xi_i)
 =\omega_j\widehat W(\xi_j),
\]
which is precisely \eqref{eq:scalar} at $\xi_j$ by \eqref{eq:tel}.
If $i>j\ge0$ or $i\le j<0$, then $i\ne0$ and hence
$\widehat W(\xi_i)=\widehat w(\xi_i)$ by \eqref{eq:projection}.
We may therefore write
\begin{equation}\label{eq:tails}
 \omega_j\widehat h(\xi_j)=
 \begin{cases}
  \displaystyle\sum_{i>j}\omega_i\widehat w(\xi_i),&j\ge0,\\[4pt]
  \displaystyle-\sum_{i\le j}\omega_i\widehat w(\xi_i),&j<0 .
 \end{cases}
\end{equation}

For $k=0$, \eqref{eq:scalar} reduces to
\[
 (\ee^{2\pi\ii m\alpha}-1)\widehat h(m,0)
 =\widehat W(m,0)=\widehat w(m,0)
\]
by \eqref{eq:projection} and
$e_{(m,0)}\circ a=\ee^{2\pi\ii m\alpha}e_{(m,0)}$.
Since $\widehat w(0,0)=0$ and $\alpha$ is irrational, we set
\begin{equation}\label{eq:horizontal}
 \widehat h(m,0)=
 \begin{cases}
 \dfrac{\widehat w(m,0)}{\ee^{2\pi\ii m\alpha}-1}, & m\ne0,\\[6pt]
 0, & m=0.
 \end{cases}
\end{equation}

As $S_Nw=w$, \eqref{eq:horizontal} implies $\widehat h(m,0)=0$
for $|m|>N$.
For $k\ne0$, let
$t=m_0/k\in[-1/2,1/2)$. If $i>j\ge0$, then $i+j+2t\ge1+2t\ge0$,
while $i+j+2t<0$ if $i\le j<0$. In either case,
\begin{equation}\label{eq:freq-order}
 m_i^2-m_j^2=k^2(i-j)(i+j+2t)\ge0 .
\end{equation}
If $|\xi_j|>N$, then $|\xi_i|\ge|\xi_j|>N$ and
$\widehat w(\xi_i)=0$ for every $i$ in \eqref{eq:tails}.
Thus $\widehat h(\xi_j)=0$. Consequently $h$ is a trigonometric
polynomial satisfying $S_Nh=h$ and \eqref{eq:scalar}.

Since $\mathcal R_{-k}=-\mathcal R_k$, the frequencies and weights
corresponding to $(-m_0,-k)$ are $-\xi_j$ and $\overline{\omega_j}$
by \eqref{eq:orbits} and \eqref{eq:weights}.
As $\widehat w(-\xi)=\overline{\widehat w(\xi)}$ by \eqref{eq:w},
it follows from \eqref{eq:tails} and \eqref{eq:horizontal} that
$\widehat h(-\xi)=\overline{\widehat h(\xi)}$. Hence $h$ is real.

By \eqref{eq:split}, \eqref{eq:ham} and \eqref{eq:obs-field},
\[
 \|f-L_aX_h\|_1
 \le\|f-AX_w\|_1+C\|X_{\Pi w}\|_1
 \le CN^3(\epsilon^2+\epsilon^{6/5})
       +C_r(N^{3-r}+N^{4-r})\|f\|_r .
\]
Since $\epsilon<1$ and $N\ge2$, this implies \eqref{eq:linerror}.

For the estimates in \eqref{eq:X}, let $r\ge1$. By \eqref{eq:w}
and \eqref{eq:decay}, for $0<|\xi|\le N$ we have
\begin{equation}\label{eq:w-decay}
 |\xi|^r|\widehat w(\xi)|
 \le \frac{|\xi|^r}{2\pi}\big(|\widehat u(\xi)|+|\widehat v(\xi)|\big)
 \le C_r\|f\|_r .
\end{equation}
For $k\ne0$, every nonzero summand in \eqref{eq:tails} satisfies
$|\xi_j|\le|\xi_i|\le N$ by \eqref{eq:freq-order}.
At most $2N+1$ distinct integers $m_i$ lie in $[-N,N]$, so
\eqref{eq:w-decay} implies
\[
 |\xi_j|^r|\widehat h(\xi_j)|
 \le \sum_{|\xi_j|\le|\xi_i|\le N}|\xi_i|^r|\widehat w(\xi_i)|
 \le C_r(2N+1)\|f\|_r .
\]
For $k=0$ and $0<|m|\le N$, we have by \eqref{eq:dio} and \eqref{eq:horizontal}
\[
 |m|^r|\widehat h(m,0)|
 \le\gamma^{-1}|m|^\tau |m|^r|\widehat w(m,0)|
 \le C_r N^\tau\|f\|_r.
\]
Thus for every integer $r\ge1$ and $0<|\xi|\le N$,
\begin{equation}\label{eq:h}
 |\xi|^r|\widehat h(\xi)|\le C_r(N+N^\tau)\|f\|_r.
\end{equation}

Since $\mathcal F_\xi(X_h)=2\pi\ii(-k,m)\widehat h(\xi)$, by
\eqref{eq:synthesis} and \eqref{eq:h} we have
\[
 \|X_h\|_r
 \le C_r\sum_{0<|\xi|\le N}|\xi|^{r+1}|\widehat h(\xi)|
 \le C_r(N+N^\tau)\|f\|_r\sum_{0<|\xi|\le N}|\xi|
 \le C_r N^\nu\|f\|_r ,
\]
where $\sum_{0<|\xi|\le N}|\xi|=4\sum_{1\le\ell\le N}\ell^2\le CN^3$.
Moreover, by $|\xi|^3\le N|\xi|^2$ for $|\xi|\le N$ and
\eqref{eq:h} with $r=1$, we obtain
\[
 \|X_h\|_2\le CN\sum_{0<|\xi|\le N}|\xi|^2|\widehat h(\xi)|
 \le CN^4(N+N^\tau)\epsilon\le CN^{\nu+1}\epsilon .\qedhere
\]
\end{proof}

\subsection{A Hamiltonian change of coordinates}\label{sec:hamiltonian}

Let $\Psi=\Id+d$ be a smooth area-preserving diffeomorphism of $\R^2$
with $d$ periodic. For any $\ell\in\Z^2$ we have
$\Psi^{\pm1}(z+\ell)=\Psi^{\pm1}(z)+\ell$. It follows from
\eqref{eq:deck} that
\[
 \Psi F\Psi^{-1}(z+\ell)=\Psi F\Psi^{-1}(z)+A\ell .
\]
Hence $f_+=\Psi F\Psi^{-1}-a$ is periodic.
From $\Psi F=F+d\circ F=a+Ad+f_+\circ\Psi$ we obtain
\begin{equation}\label{eq:conj}
 f_+\circ\Psi=f+d\circ F-Ad.
\end{equation}
Since $F$ and $\Psi$ preserve $\lambda$ and $\langle f\rangle=0$,
\eqref{eq:conj} implies
\begin{equation}\label{eq:newmean}
 \langle f_+\rangle=\langle f_+\circ\Psi\rangle
 =\langle f\rangle+\langle d\circ F\rangle-A\langle d\rangle
 =(I-A)\langle d\rangle .
\end{equation}

Let $w$ be a smooth periodic function or vector field and let
$T(z)=Bz+b_0+\zeta(z)$, where $B$ is a $2\times2$ integer
matrix, $b_0\in\R^2$ and $\zeta\colon\R^2\to\R^2$ is smooth and
periodic. Since $T(z+\ell)=T(z)+B\ell$ for $\ell\in\Z^2$,
$w\circ T$ is periodic. If $\|DT\|_0\le K$, then for every integer $r\ge1$,
\begin{equation}\label{eq:comp}
 \|w\circ T\|_r\le C_{r,K}\big(\|w\|_r+\|w\|_1\|\zeta\|_r\big).
\end{equation}
Indeed, $\|w\circ T\|_0\le\|w\|_0$ and
$D(w\circ T)=(Dw\circ T)DT$. For $2\le j\le r$ we have
$D^jT=D^j\zeta$. By \cite[Proposition~C.1, (130)]{BDIS},
applied to each component of $w$,
\[
 \|D^j(w\circ T)\|_0
 \le C_j\big(\|Dw\|_0\|D^jT\|_0
           +\|Dw\|_{j-1}\|DT\|_0^j\big)
 \le C_j\big(\|w\|_1\|\zeta\|_j+K^j\|w\|_j\big).
\]

\begin{proposition}\label{prop:step}
Assume \eqref{eq:dio} and let $\nu=\lceil\tau\rceil+4$.
Suppose that $F=a+f$ satisfies the hypotheses of
Proposition~\ref{prop:obs} and put $\epsilon=\|f\|_1$.
There exists $c=c(\gamma,\tau)>0$ such that for every $N\ge2$
with $N^\nu\epsilon\le c$ one can find a smooth area-preserving
diffeomorphism $\Psi=\Id+d$, with $d$ periodic, such that
\[
 \Psi F\Psi^{-1}=a+f_+,\qquad \langle d\rangle=\langle f_+\rangle=0.
\]
For every integer $r\ge4$ we have
\begin{equation}\label{eq:low}
 \|f_+\|_1\le C\big(N^3\epsilon^{6/5}+N^{2\nu+1}\epsilon^2\big)
          +C_r N^{4-r}\|f\|_r,
\end{equation}
and for every integer $r\ge1$,
\begin{equation}\label{eq:high}
 \|f_+\|_r+\|\Psi-\Id\|_r+\|\Psi^{-1}-\Id\|_r
 \le C_r N^\nu\|f\|_r.
\end{equation}
\end{proposition}

\begin{proof}
Let $X=X_h$ be as in Lemma~\ref{lem:linear}. By \eqref{eq:conj},
\[
 f_+\circ\Psi=f+L_ad+(d\circ F-d\circ a).
\]
In view of \eqref{eq:linerror}, we take $\Psi=\Phi_1=\Id+d$,
where $\Phi_t$ is the flow of $-X$.

\smallskip\noindent\textit{Step 1. Estimates for the Hamiltonian flow.}\quad
For any $\ell\in\Z^2$, both $\Phi_t(z+\ell)$ and $\Phi_t(z)+\ell$
satisfy $\dot w=-X(w)$ with $w(0)=z+\ell$ by periodicity of $X$.
Thus $\Phi_t(z+\ell)=\Phi_t(z)+\ell$ and in particular $d$ is periodic.
The derivative of $\Phi_t$ satisfies
\begin{equation}\label{eq:variational}
 \partial_t D\Phi_t=-(DX\circ\Phi_t)D\Phi_t,\qquad D\Phi_0=I.
\end{equation}
As $\diver X=-h_{yx}+h_{xy}=0$, Liouville's formula applied
to \eqref{eq:variational} yields
\begin{equation}\label{eq:liouville}
 \partial_t\det D\Phi_t
 =-\big((\diver X)\circ\Phi_t\big)\det D\Phi_t=0 .
\end{equation}
Thus $\det D\Phi_t=\det D\Phi_0=1$ for all $t\in\R$.
Since
\begin{equation}\label{eq:flowint}
 \Phi_t-\Id=-\int_0^t X\circ\Phi_s\,\dd s
\end{equation}
and $\Phi_s$ preserves $\lambda$, we have
\[
 \langle\Phi_t-\Id\rangle
 =-\int_0^t\langle X\circ\Phi_s\rangle\,\dd s
 =-t\langle X\rangle=t(\langle h_y\rangle,-\langle h_x\rangle)=0
\]
by the periodicity of $h$. In particular, $\langle d\rangle=0$ and hence $\langle f_+\rangle=0$
by \eqref{eq:newmean}.

By \eqref{eq:X} there exists $B_1=B_1(\gamma,\tau)\ge1$ such that
$\|X\|_1\le B_1N^\nu\epsilon$. Taking $c=B_1^{-1}$, we have
$\|X\|_1\le1$ whenever $N^\nu\epsilon\le c$.
For $0\le t\le1$ it follows from \eqref{eq:variational} that
\[
 \|D\Phi_{\pm t}\|_0
 \le 1+C\|X\|_1\int_0^t\|D\Phi_{\pm s}\|_0\,\dd s .
\]
Applying Gronwall's inequality, we obtain
\begin{equation}\label{eq:Dflow}
 \sup_{|t|\le1}\|D\Phi_t\|_0\le\exp(C\|X\|_1)\le C' .
\end{equation}

By \eqref{eq:Dflow}, the constant in \eqref{eq:comp} for
$T=\Phi_{\pm s}$ is independent of $s\in[0,1]$.
It follows from \eqref{eq:flowint} that for $r\ge1$ and $0\le t\le1$,
\[
 \|\Phi_{\pm t}-\Id\|_r
 \le\int_0^t\|X\circ\Phi_{\pm s}\|_r\,\dd s
 \le C_r t\|X\|_r
   +C_r\|X\|_1\int_0^t\|\Phi_{\pm s}-\Id\|_r\,\dd s .
\]
By Gronwall's inequality,
$\|\Phi_{\pm t}-\Id\|_r\le C_r\|X\|_r\exp(C_r\|X\|_1)$ for
$0\le t\le1$. Since $\|X\|_1\le1$ and $\Psi^{\pm1}=\Phi_{\pm1}$,
we deduce from \eqref{eq:X} that
\begin{equation}\label{eq:flow}
 \|\Psi^{\pm1}-\Id\|_r
 \le\sup_{|t|\le1}\|\Phi_t-\Id\|_r
 \le C_r\|X\|_r\le C_rN^\nu\|f\|_r .
\end{equation}

\smallskip\noindent\textit{Step 2. The $C^1$ estimate.}\quad
By \eqref{eq:conj} and \eqref{eq:cohom},
\begin{equation}\label{eq:remainder}
 f_+\circ\Psi-(f-L_aX)
 =(d+X)\circ F-A(d+X)+X\circ a-X\circ F .
\end{equation}
In estimating $X\circ a-X\circ F$ in $C^1$ we shall need two
derivatives of $X$ but only one of $f$.

For lifts $T,S$ with periodic difference and
$\max\{\|DT\|_0,\|DS\|_0\}\le K$,
\[
 D(X\circ T-X\circ S)
 =(DX\circ T-DX\circ S)DT+(DX\circ S)(DT-DS).
\]
Hence by the mean value theorem,
\begin{equation}\label{eq:difference}
 \|X\circ T-X\circ S\|_1\le C_K\|X\|_2\|T-S\|_1.
\end{equation}
Since $\|DF\|_0\le 1+\epsilon<2$, \eqref{eq:Dflow} allows us to take
$K=\max\{2,C'\}$ in \eqref{eq:difference} for both
$(T,S)=(\Id,\Phi_t)$, $0\le t\le1$, and $(T,S)=(a,F)$.
By \eqref{eq:flowint}, $d+X=\int_0^1(X-X\circ\Phi_t)\,\dd t$.
Thus \eqref{eq:difference} and \eqref{eq:flow} imply
\begin{align*}
 \|d+X\|_1
 &\le C\|X\|_2\sup_{0\le t\le1}\|\Phi_t-\Id\|_1
 \le C\|X\|_2\|X\|_1,\\
 \|X\circ a-X\circ F\|_1&\le C\|X\|_2\|F-a\|_1=C\|X\|_2\epsilon .
\end{align*}
Also, $\|(d+X)\circ F\|_1\le C\|d+X\|_1$ by the chain rule,
since $\|DF\|_0<2$. Thus by \eqref{eq:remainder} and \eqref{eq:X},
\begin{equation}\label{eq:nonlinear}
 \|f_+\circ\Psi-(f-L_aX)\|_1
 \le C\|X\|_2(\|X\|_1+\epsilon)
 \le CN^{2\nu+1}\epsilon^2.
\end{equation}
By the chain rule and \eqref{eq:Dflow},
\[
 Df_+=\big(D(f_+\circ\Psi)\circ\Psi^{-1}\big)D\Psi^{-1},
 \qquad \|D\Psi^{-1}\|_0=\|D\Phi_{-1}\|_0\le C .
\]
We conclude from \eqref{eq:nonlinear} and \eqref{eq:linerror} that
\begin{align*}
 \|f_+\|_1
 &\le C\|f_+\circ\Psi\|_1
 \le C\big(\|f-L_aX\|_1+N^{2\nu+1}\epsilon^2\big)\\
 &\le C\big(N^3\epsilon^{6/5}+N^{2\nu+1}\epsilon^2\big)
      +C_r N^{4-r}\|f\|_r .
\end{align*}
This proves \eqref{eq:low}.

\smallskip\noindent\textit{Step 3. Higher-order estimates.}\quad
Let $r\ge1$. As $\|DF\|_0<2$, it follows from \eqref{eq:conj}
and \eqref{eq:comp} with $T=F$ and $w=d$ that
\[
 \|f_+\circ\Psi\|_r
 \le C_r\big(\|f\|_r+\|d\|_r+\|d\|_1\|f\|_r\big)
 \le C_r N^\nu\|f\|_r ,
\]
where we used $\|d\|_r\le C_rN^\nu\|f\|_r$ and
$\|d\|_1\le CN^\nu\epsilon\le Cc$ from \eqref{eq:flow}.
In particular, for $r=1$ we have $\|f_+\circ\Psi\|_1\le C N^\nu\epsilon\le Cc$.

Since $f_+=(f_+\circ\Psi)\circ\Psi^{-1}$ and
$\|D\Psi^{-1}\|_0\le C'$ by \eqref{eq:Dflow}, we have by
\eqref{eq:comp} and \eqref{eq:flow}
\[
 \begin{aligned}
 \|f_+\|_r
 &\le C_r\big(\|f_+\circ\Psi\|_r+
      \|f_+\circ\Psi\|_1\|\Psi^{-1}-\Id\|_r\big)\\
 &\le C_r\big(N^\nu\|f\|_r+c\|\Psi^{-1}-\Id\|_r\big)
 \le C_r N^\nu\|f\|_r .
 \end{aligned}
\]
Together with \eqref{eq:flow} this proves \eqref{eq:high}.
\end{proof}

\subsection{Proof of Theorem~\ref{thm:single}}

Any map conjugate to $a$ has no periodic points. Conversely, let
$F=a+f$ be a smooth area-preserving diffeomorphism without periodic
points and suppose that $\langle f\rangle=0$. We shall construct
a conjugacy to $a$ for $\|f\|_{r_0}<\varepsilon_0$, with $r_0$
and $\varepsilon_0$ chosen below.

\smallskip\noindent\textit{Step 1. Induction at orders $1$ and $r_0$.}\quad
Starting with $F_0=F$ and $f_0=f$, we apply
Proposition~\ref{prop:step} successively to obtain
\begin{equation}\label{eq:iterate}
 F_{j+1}=\Psi_j F_j\Psi_j^{-1}=a+f_{j+1}.
\end{equation}
At the $j$th step we use the truncation parameter $N_j$, where
$N_0\ge2$ and $N_{j+1}=N_j^{1+1/p}$. For suitable positive
integers $p,q,r_0$ we shall prove by induction that
\begin{equation}\label{eq:ind}
 \|f_j\|_1\le N_j^{-p},\qquad \|f_j\|_{r_0}\le N_j^q .
\end{equation}

Under \eqref{eq:ind}, the powers of $N_j$ in \eqref{eq:low}
with $r=r_0$ are $3-6p/5$, $2\nu+1-2p$ and $4-r_0+q$.
Since $N_{j+1}^{-p}=N_j^{-p-1}$ and
$N_{j+1}^q=N_j^{q+q/p}$, we choose the integers $p,q,r_0$ so that
both \eqref{eq:low} and \eqref{eq:high} gain a factor $N_j^{-2}$
relative to the bounds in \eqref{eq:ind} at step $j+1$. Set
\begin{equation}\label{eq:scales}
 p=\max\{30,2\nu+4\},\qquad q=p(\nu+2),\qquad r_0=p+q+7 .
\end{equation}
Since $p/5\ge6$, $p\ge2\nu+4$ and $q/p=\nu+2$, we have
\begin{equation}\label{eq:powers}
 \max\{3-6p/5,2\nu+1-2p\}\le -p-3=4-r_0+q,\qquad
 N_{j+1}^q=N_j^{q+\nu+2}.
\end{equation}

With $\eta$ and $c$ as in Propositions~\ref{prop:obs}
and~\ref{prop:step}, assume for the moment that
\begin{equation}\label{eq:start}
 N_0^{-p}<\eta,\qquad N_0^{\nu-p}\le c .
\end{equation}
Suppose that $F_j$ preserves area, has no periodic points and satisfies
$\langle f_j\rangle=0$ and \eqref{eq:ind}. By \eqref{eq:scales} we have
$p>\nu$, so
\[
 \|f_j\|_1\le N_j^{-p}\le N_0^{-p}<\eta,\qquad
 N_j^\nu\|f_j\|_1\le N_j^{\nu-p}\le N_0^{\nu-p}\le c .
\]
By Proposition~\ref{prop:step} at scale $N_j$, $\langle f_{j+1}\rangle=0$.
Since $\Psi_j$ preserves area, $F_{j+1}=\Psi_j F_j\Psi_j^{-1}$
also preserves area and has no periodic points.

At $r=r_0$, the estimates \eqref{eq:low} and \eqref{eq:high} together
with \eqref{eq:ind} and \eqref{eq:powers} yield
\begin{equation}\label{eq:induction-step}
 \begin{aligned}
 \|f_{j+1}\|_1
 &\le C_{r_0}\big(N_j^{3-6p/5}+N_j^{2\nu+1-2p}+N_j^{4-r_0+q}\big)\\
 &\le B N_j^{-p-3}=B N_j^{-2}N_{j+1}^{-p},\\
 \|f_{j+1}\|_{r_0}
 &\le B N_j^{\nu+q}=B N_j^{-2}N_{j+1}^q ,
 \end{aligned}
\end{equation}
where $B$ is independent of $F$, $j$ and $N_0$.

Choose $N_0\ge2$ satisfying \eqref{eq:start} and $N_0^2\ge B$, and let
$\varepsilon_0=N_0^{-p}$. For $\|f\|_{r_0}<\varepsilon_0$ we have
\[
 \|f_0\|_1\le\|f_0\|_{r_0}=\|f\|_{r_0}<N_0^{-p}\le N_0^q .
\]
Since $BN_j^{-2}\le BN_0^{-2}\le1$, \eqref{eq:induction-step}
proves \eqref{eq:ind} for all $j\ge0$ by induction.

\smallskip\noindent\textit{Step 2. Higher derivatives and summability.}\quad
Let $R\ge1$ be an integer. By \eqref{eq:high},
$\|f_{j+1}\|_R\le C_RN_j^\nu\|f_j\|_R$. Choose $J=J(R)$ such that
$N_J^2\ge C_R$. Since $N_{j+1}^q=N_j^{q+\nu+2}$ by
\eqref{eq:powers}, for any $j\ge J$ we have
\[
 \frac{\|f_{j+1}\|_R}{N_{j+1}^q}
 \le \frac{C_R}{N_j^2}\frac{\|f_j\|_R}{N_j^q}
 \le \frac{\|f_j\|_R}{N_j^q}.
\]
It follows that
\begin{equation}\label{eq:allorders}
 M_R(F)\coloneqq\sup_{j\ge0}\frac{\|f_j\|_R}{N_j^q}
 =\max_{0\le j\le J}\frac{\|f_j\|_R}{N_j^q}<\infty .
\end{equation}

For a smooth periodic vector field $w$ and integers $1<r<R$,
\begin{equation}\label{eq:interp}
 \|w\|_r\le C_R\|w\|_1^{1-\theta}\|w\|_R^\theta,
 \qquad \theta=\frac{r-1}{R-1}.
\end{equation}
Indeed, for $2\le\ell\le r$, it follows from
\cite[Appendix~C, (128)]{BDIS} applied to the components of $Dw$
at orders $\ell-1$ and $R-1$ that
\[
 \|D^\ell w\|_0\le C_R\|w\|_1^{1-\theta_\ell}\|w\|_R^{\theta_\ell},
 \qquad \theta_\ell=\frac{\ell-1}{R-1}.
\]
Since $\theta_\ell\le\theta$ and $\|w\|_1\le\|w\|_R$,
\[
 \|w\|_1\le\|w\|_1^{1-\theta_\ell}\|w\|_R^{\theta_\ell}
 \le\|w\|_1^{1-\theta}\|w\|_R^\theta .
\]
This proves \eqref{eq:interp}.

We claim that for every integer $r\ge1$ and all $j\ge0$,
\begin{equation}\label{eq:decay-iterates}
 \|f_j\|_r\le C_{r,F}N_j^{-\nu-1}.
\end{equation}
For $r=1$ this follows from \eqref{eq:ind} since $p>\nu+1$.
Let $r>1$. As $q$ in \eqref{eq:allorders} is independent of $R$,
we can choose an integer $R>r$ such that
\[
 (p+q)\theta<p-\nu-1,\qquad \theta=\frac{r-1}{R-1}.
\]
By \eqref{eq:interp}, \eqref{eq:ind} and \eqref{eq:allorders},
\begin{align*}
 \|f_j\|_r
 &\le C_R\|f_j\|_1^{1-\theta}\|f_j\|_R^\theta
 \le C_R(N_j^{-p})^{1-\theta}\big(M_R(F)N_j^q\big)^\theta\\
 &=C_R M_R(F)^\theta N_j^{-p+(p+q)\theta}
 \le C_{r,F} N_j^{-\nu-1}.
\end{align*}

Let $d_j=\Psi_j-\Id$. By \eqref{eq:high} and \eqref{eq:decay-iterates},
for every integer $r\ge1$ we have
\begin{equation}\label{eq:sum}
 \sum_{j\ge0}\|d_j\|_r
 \le C_r\sum_{j\ge0}N_j^\nu\|f_j\|_r
 \le C_{r,F}\sum_{j\ge0}N_j^{-1}<\infty,
\end{equation}
since $N_{j+1}/N_j=N_j^{1/p}\ge N_0^{1/p}>1$.

\smallskip\noindent\textit{Step 3. Convergence of the conjugacies.}\quad
Put $H_0=\Id$ and $H_{j+1}=\Psi_j H_j$ for $j\ge0$.
Since $F_0=F$, it follows by induction from \eqref{eq:iterate} that
\begin{equation}\label{eq:partial-conj}
 H_jF=F_jH_j=(a+f_j)H_j\quad\text{on }\R^2.
\end{equation}
Write $H_j=\Id+h_j$. Then $h_0=0$ and
\[
 h_{j+1}-h_j=d_j\circ H_j=d_j\circ(\Id+h_j).
\]
Each $d_j$ is periodic, so by induction $h_j$ is periodic for every
$j\ge0$.
By the chain rule,
\[
 \|DH_{j+1}(z)\|_{\mathrm{op}}
 =\|(I+Dd_j(H_jz))DH_j(z)\|_{\mathrm{op}}
 \le (1+C\|d_j\|_1)\|DH_j(z)\|_{\mathrm{op}} .
\]
As $DH_0=I$, we obtain by \eqref{eq:sum}
\begin{equation}\label{eq:partial-derivative}
 \|DH_j(z)\|_{\mathrm{op}}
 \le\prod_{i=0}^{j-1}(1+C\|d_i\|_1)
 \le\exp\Big(C\sum_{i\ge0}\|d_i\|_1\Big)<\infty .
\end{equation}
Thus $\sup_j\|DH_j\|_0<\infty$. By \eqref{eq:comp} with $T=H_j$
and $w=d_j$, for every $r\ge1$ we have
\begin{equation}\label{eq:Hdiff}
 \|h_{j+1}-h_j\|_r
 \le C_{r,F}\big(\|d_j\|_r+\|d_j\|_1\|h_j\|_r\big)
 \le C_{r,F}\|d_j\|_r(1+\|h_j\|_r).
\end{equation}
Since $h_0=0$, it follows from \eqref{eq:Hdiff} and \eqref{eq:sum} that
\begin{align*}
 1+\|h_{j+1}\|_r
 &\le(1+C_{r,F}\|d_j\|_r)(1+\|h_j\|_r)\\
 &\le\prod_{i=0}^j(1+C_{r,F}\|d_i\|_r)
 \le\exp\Big(C_{r,F}\sum_{i\ge0}\|d_i\|_r\Big)<\infty .
\end{align*}
In particular, $\sup_j\|h_j\|_r<\infty$. It follows from
\eqref{eq:Hdiff} that
\[
 \sum_{j\ge0}\|h_{j+1}-h_j\|_r
 \le C_{r,F}\sum_{j\ge0}\|d_j\|_r<\infty .
\]
As $r\ge1$ is arbitrary, $(h_j)$ converges in every $C^r$ to a smooth
periodic map $h$.

Let $H=\Id+h$. By $C^1$ convergence we have
$\det DH=\lim_{j\to\infty}\det DH_j=1$, and hence $H$ is a local
diffeomorphism of $\T^2$. Since $\Id+th$, $0\le t\le1$, is a homotopy
from $\Id$ to $H$, we have $\deg H=1$. By the degree formula,
for any $w\in\T^2$ we have
\begin{equation}\label{eq:degree}
 \#H^{-1}(w)=\sum_{z\in H^{-1}(w)}\operatorname{sgn}\det DH(z)
 =\deg H=1 ,
\end{equation}
which shows that $H$ is an area-preserving diffeomorphism of $\T^2$.
The lift maps each fiber $z+\Z^2$ bijectively onto $H(z)+\Z^2$
by $H(z+\ell)=H(z)+\ell$, and is therefore a diffeomorphism of $\R^2$.

By \eqref{eq:ind}, $\|f_j\circ H_j\|_0\le\|f_j\|_0\le N_j^{-p}\to0$,
so we may pass to the limit in \eqref{eq:partial-conj} to obtain
\begin{equation}\label{eq:lift}
 HF=\lim_{j\to\infty}H_jF=\lim_{j\to\infty}(a+f_j)H_j=aH
 \quad\text{on }\R^2 .
\end{equation}
Hence $HFH^{-1}=a$ on $\T^2$.\qed

\begin{remark}
Suppose $F$ satisfies the hypotheses of Theorem~\ref{thm:single}
and has no periodic points. By \eqref{eq:rotation} and \eqref{eq:twist},
$\rho_x(F)=\{\alpha\}$ and $\partial_x(\pi_2 F)>0$.
After interchanging the coordinates as in Section~\ref{sec:twist},
we can apply \cite[Theorem~A]{AZLA}.
In our coordinates, the continuous map
$\widehat p\colon\R\times\T\to\R$ and the Lipschitz graphs
$\widehat L_t$, $t\in\R$, in \cite[(14)--(15) and Lemma~3.12]{AZLA}
satisfy
\[
 \widehat p(x+1,y)=\widehat p(x,y)+1,\qquad
 \widehat p\circ F=\widehat p+\alpha,\qquad
 \widehat L_t\subset\widehat p^{-1}(t).
\]
Since $\widehat L_{t+1}=\widehat L_t+(1,0)$, the graphs descend
to a foliation of $\T^2$ with leaves $L_t$, $t\in\T$.
The map $\widehat p$ induces a continuous map $p\colon\T^2\to\T$
with $p\circ F=p+\alpha$ and $L_t\subset p^{-1}(t)$.
Conversely, each $z\in p^{-1}(t)$ lies on some $L_s$, and then
$s=p(z)=t$. Hence $L_t=p^{-1}(t)$.

Let $q=\pi_1\circ H\bmod1$. Then $q\circ F=q+\alpha$ by
\eqref{eq:lift}, and hence $(p-q)\circ F=p-q$.
For irrational $\alpha$, $a$ is uniquely ergodic
\cite[Section~2.4]{AFU}. Since $H$ preserves $\lambda$ and
$HF=aH$, $F$ is ergodic with respect to $\lambda$. Thus
$p-q=c_0$ almost everywhere for some $c_0\in\T$. By continuity
of $p-q$ and full support of $\lambda$, we have $p=q+c_0$ on
$\T^2$. Thus for every $t\in\T$,
\[
 L_{t+c_0}=p^{-1}(t+c_0)=q^{-1}(t)=H^{-1}(\{t\}\times\T),
\]
which shows that the foliation is smooth. For $z_t(y)=H^{-1}(t,y)\in L_{t+c_0}$,
\eqref{eq:lift} implies
\[
 F(z_t(y))=H^{-1}(t+\alpha,y+t)=z_{t+\alpha}(y+t).
\]
\end{remark}

\section{Action functions for commuting lifts}\label{sec:constants}

Let $D$ and $E$ be commuting area-preserving lifts with affine
parts $\overline D$ and $\overline E$, respectively. In
Proposition~\ref{prop:constant} we prove that
$c(D,E)=c(\overline D,\overline E)$, where $c$ is defined in
\eqref{eq:comm}.

\subsection{Affine maps and action functions}

Let $\mathcal G$ be the group of lifts to $\R^2$ of smooth
diffeomorphisms of $\T^2$ preserving $\omega=\dd x\wedge\dd y$.
Write $DE=D\circ E$ and $T_v(z)=z+v$ for $v\in\R^2$.
For $D\in\mathcal G$ and $\ell\in\Z^2$ we have
$D(z+\ell)=D(z)+B\ell$,
where $B\in\mathrm{SL}(2,\Z)$ represents the action of the underlying
torus diffeomorphism on $H_1(\T^2,\Z)$ in the standard basis.
Write $D(z)=Bz+u_D(z)$ with $u_D$ periodic. The \emph{affine part}
of $D$ is
\begin{equation}\label{eq:affine-part}
 \overline D(z)=Bz+\langle u_D\rangle .
\end{equation}

If $E\in\mathcal G$ and $E(z)=B'z+u_E(z)$, then
\[
 \begin{aligned}
 u_{DE}(z)&=DE(z)-BB'z=B u_E(z)+u_D(Ez),\\
 \langle u_{DE}\rangle&=B\langle u_E\rangle+\langle u_D\rangle .
 \end{aligned}
\]
Since $E$ preserves $\lambda$ on $\T^2$, we have
$\langle u_D\circ E\rangle=\langle u_D\rangle$. It follows from \eqref{eq:affine-part} that
\begin{equation}\label{eq:mean-product}
 \overline{DE}=\overline D\,\overline E,\qquad
 \overline{D^{-1}}=(\overline D)^{-1}.
\end{equation}

Let $\theta=x\,\dd y$ on $\R^2$, so that $\dd\theta=\omega$.
For $D=(X,Y)\in\mathcal G$ the form $D^*\theta-\theta$ is closed,
since $\dd(D^*\theta-\theta)=D^*\omega-\omega=0$. As $\R^2$ is
simply connected, there is a function $S_D$, unique up to an
additive constant, such that
\begin{equation}\label{eq:action}
 \dd S_D=D^*\theta-\theta=X\,\dd Y-x\,\dd y.
\end{equation}
Such a primitive $S_D$ is called an \emph{action function} of $D$.
For $D,E\in\mathcal G$, the identity
\begin{equation}\label{eq:pull}
 \dd(S_D\circ E+S_E)
 =E^*(D^*\theta-\theta)+E^*\theta-\theta=(DE)^*\theta-\theta
\end{equation}
shows that $S_D\circ E+S_E$ is an action function of $DE$.

If $DE=ED$ on $\R^2$, then $S_E\circ D+S_D$ is also an action
function of $DE$. The difference
\begin{equation}\label{eq:comm}
 c(D,E)=S_D(Ez)+S_E(z)-S_E(Dz)-S_D(z)
\end{equation}
is therefore constant in $z$, and the additive constants in $S_D$
and $S_E$ cancel.
\begin{proposition}\label{prop:constant}
If $D,E\in\mathcal G$ commute on $\R^2$, then $\overline D$
and $\overline E$ commute and
\begin{equation}\label{eq:stable}
 c(D,E)=c(\overline D,\overline E).
\end{equation}
\end{proposition}

We defer the proof to Section~\ref{sec:invariance}.
In Section~\ref{sec:action} we apply \eqref{eq:stable} to commuting
lifts $K,E\in\mathcal G$ with
\[
 \overline K(x,y)=(x+\delta,y+nx+\kappa),\qquad
 \overline E(x,y)=(x,y+t),
\]
where $n\in\Z$ and $\delta,\kappa,t\in\R$. It follows from
\eqref{eq:action} that
\[
 \dd S_{\overline K}
 =(x+\delta)(\dd y+n\,\dd x)-x\,\dd y
 =\delta\,\dd y+n(x+\delta)\,\dd x,\qquad
 \dd S_{\overline E}=0 .
\]
In particular, $\partial_y S_{\overline K}=\delta$ and
$S_{\overline E}$ is constant. Hence by \eqref{eq:stable} and
\eqref{eq:comm},
\begin{equation}\label{eq:vertical}
 c(K,E)=c(\overline K,\overline E)
       =S_{\overline K}(x,y+t)-S_{\overline K}(x,y)=\delta t .
\end{equation}

\subsection{Hamiltonian lifts and normalized action functions}

Denote by $\mathcal H$ the kernel of the homomorphism
$D\mapsto\overline D$.
By \eqref{eq:affine-part} we have
\[
 \mathcal H=\{P\in\mathcal G:P-\Id\text{ is periodic and }
                         \langle P-\Id\rangle=0\}.
\]
For any $D\in\mathcal G$, let $L=\overline D$. Since $\overline L=L$,
it follows from \eqref{eq:mean-product} that
$\overline{L^{-1}D}=L^{-1}\overline D=\Id$. Hence
\begin{equation}\label{eq:ham-factors}
 D=LP,\qquad L=\overline D,\qquad P=L^{-1}D\in\mathcal H.
\end{equation}
This factorization is unique. Indeed, if $D=L'P'$ with $L'$ affine
and $P'\in\mathcal H$, then $\overline D=L'\overline{P'}=L'$
and $P'=L^{-1}D$. The subgroup $\mathcal H$ is normal in
$\mathcal G$, since for $P\in\mathcal H$ and $E\in\mathcal G$ we have
\begin{equation}\label{eq:normal-H}
 \overline{E^{-1}PE}=(\overline E)^{-1}\overline P\,\overline E=\Id.
\end{equation}

To normalize the action functions on $\mathcal H$, we first
identify the torus maps induced by its elements. Recall that $\operatorname{Ham}(\T^2,\omega)$ consists
of the time-one maps of Hamiltonian flows
\[
 \partial_t\varphi_t=X_{H_t}\circ\varphi_t,\qquad
 \varphi_0=\Id,\qquad X_{H_t}=(-\partial_y H_t,\partial_x H_t),
\]
where $H_t$ is a smooth time-dependent function on $\T^2$.

\begin{lemma}\label{lem:ham-lifts}
Projection to $\T^2$ induces a group isomorphism
$\mathcal H\to\operatorname{Ham}(\T^2,\omega)$.
Its inverse sends $\varphi_1$ to the endpoint of the lift of
$(\varphi_t)_{0\le t\le1}$ starting at $\Id$.
\end{lemma}

\begin{proof}
Let $P\in\mathcal H$ and write $\varphi([z])=[P(z)]$ for
$[z]=z+\Z^2$. Then $\varphi$ preserves $\omega$, and
$P-\Id$ is periodic with mean zero. Hence $\varphi$ is Hamiltonian by
\cite[Theorem~6.1.1, \textup{(ii)}$\Rightarrow$\textup{(i)}]{Abbondandolo}.

Conversely, lift a Hamiltonian flow $\varphi_t$ to $P_t$ on $\R^2$
with $P_0=\Id$. The vector field $X_{H_t}$ is periodic, so $P_t$
commutes with integer translations and $P_t-\Id$ is periodic.
Since $\varphi_t$ preserves area and the partial derivatives of
the periodic function $H_t$ have mean zero,
\[
 \frac{\dd}{\dd t}\langle P_t-\Id\rangle
 =\langle X_{H_t}\circ P_t\rangle=\langle X_{H_t}\rangle=0.
\]
Thus $\langle P_1-\Id\rangle=0$ and $P_1\in\mathcal H$.
If $P'_1\in\mathcal H$ is another lift of $\varphi_1$, then
$P'_1-P_1$ is a constant integer vector. In particular,
\[
 P'_1-P_1=\langle P'_1-\Id\rangle-\langle P_1-\Id\rangle=0.
\]
Thus every $\varphi_1\in\operatorname{Ham}(\T^2,\omega)$ has a unique lift
in $\mathcal H$. Since the projection is bijective and preserves composition,
it is a group isomorphism.
\end{proof}

Fix $z_0\in\R^2$. For $D,E\in\mathcal G$ the two-cocycle of
Ismagilov, Losik and Michor \cite[Section~3]{ILM06} is
\begin{equation}\label{eq:ilm}
 C_{z_0}(D,E)=\int_{z_0}^{Ez_0}(D^*\theta-\theta)
             =S_D(Ez_0)-S_D(z_0).
\end{equation}
For commuting $D,E$, by \eqref{eq:comm} we have
$c(D,E)=C_{z_0}(D,E)-C_{z_0}(E,D)$.

By \eqref{eq:pull}, $S_{PQ}$ and $S_P\circ Q+S_Q$ differ by a constant.
We show that a single choice of $S_P$ for each $P\in\mathcal H$
makes this constant zero for all $P,Q\in\mathcal H$.

\begin{lemma}\label{lem:normalized-action}
One can choose the action functions $S_P$ for $P\in\mathcal H$
so that for all $P,Q\in\mathcal H$,
\begin{equation}\label{eq:product}
 S_{PQ}=S_P\circ Q+S_Q.
\end{equation}
\end{lemma}

\begin{proof}
For each $P\in\mathcal H$ choose the action function $S_P^0$
with $S_P^0(z_0)=0$. For $P,Q\in\mathcal H$, \eqref{eq:pull} shows that
$S_P^0\circ Q+S_Q^0-S_{PQ}^0$ is constant. Evaluating at $z_0$
and using \eqref{eq:ilm}, we get
\[
 S_P^0\circ Q+S_Q^0-S_{PQ}^0=S_P^0(Qz_0)=C_{z_0}(P,Q).
\]

For a Hamiltonian isotopy $(\varphi_t)_{0\le t\le1}$ on $\T^2$
with $\varphi_0=\Id$, let $(P_t)_{0\le t\le1}$ be its lift with
$P_0=\Id$. By Lemma~\ref{lem:ham-lifts}, the correspondence
$\varphi_1\mapsto P_1$ identifies $\operatorname{Ham}(\T^2,\omega)$
with $\mathcal H$. Since $\T^2$ is closed and $\omega$ lifts to
$\dd\theta$ on $\R^2$, it follows from Gal and K\k{e}dra
\cite[Theorem~1.4 and its proof]{GK12} that $C_{z_0}$ restricted to
$\mathcal H$ is a coboundary. That is, there exists a function
$r\colon\mathcal H\to\R$ such that for all $P,Q\in\mathcal H$,
\[
 C_{z_0}(P,Q)=r(P)+r(Q)-r(PQ).
\]
For each $P\in\mathcal H$ let $S_P=S_P^0-r(P)$. Then
$\dd S_P=\dd S_P^0$ and for any $P,Q\in\mathcal H$ we have
\[
 S_P\circ Q+S_Q-S_{PQ}
 =C_{z_0}(P,Q)-r(P)-r(Q)+r(PQ)=0 .
 \qedhere
\]
\end{proof}

\subsection{Composition of action functions}\label{sec:invariance}

Let $S_P$, $P\in\mathcal H$, be as in Lemma~\ref{lem:normalized-action}.
By \eqref{eq:product} with $P=Q=\Id$, $S_{\Id}=0$.
Choose an action function $S_L$ for each affine lift $L\ne\Id$.
For $D=LP$ as in \eqref{eq:ham-factors}, put
\begin{equation}\label{eq:extend-action}
 S_D=S_L\circ P+S_P.
\end{equation}
By \eqref{eq:pull} this is an action function of $D$. It reduces
to $S_P$ when $L=\Id$ and to $S_L$ when $P=\Id$.

For $D,E\in\mathcal G$, both $S_D\circ E+S_E$ and $S_{DE}$
are action functions of $DE$. Their difference
\begin{equation}\label{eq:delta}
 \Delta(D,E)=S_D\circ E+S_E-S_{DE}
\end{equation}
is therefore constant, whether or not $D$ and $E$ commute.

\begin{proof}[Proof of Proposition~\ref{prop:constant}]
We prove that for all $D,E\in\mathcal G$,
\begin{equation}\label{eq:delta-affine}
 \Delta(D,E)=\Delta(\overline D,\overline E).
\end{equation}

Let $U\in\mathcal G$. Since $S_D\circ E+S_E-S_{DE}$ is constant,
we may compose it with $U$ in \eqref{eq:delta}. Thus
\begin{equation}\label{eq:delta-cocycle}
 \begin{aligned}
 \Delta(D,E)+\Delta(DE,U)
 &=(S_D\circ E+S_E-S_{DE})\circ U+S_{DE}\circ U+S_U-S_{DEU}\\
 &=S_D\circ EU+S_E\circ U+S_U-S_{DEU}\\
 &=\Delta(D,EU)+\Delta(E,U).
 \end{aligned}
\end{equation}

Write $D=LP$ with $L=\overline D$ and $P\in\mathcal H$.
If $Q\in\mathcal H$, then $DQ=L(PQ)$. By \eqref{eq:extend-action}
and \eqref{eq:product},
\[
 S_{DQ}=S_L\circ PQ+S_{PQ}
       =(S_L\circ P+S_P)\circ Q+S_Q=S_D\circ Q+S_Q.
\]
Thus $\Delta(D,Q)=0$ whenever $D\in\mathcal G$ and $Q\in\mathcal H$.
In particular, $\Delta(DE,Q)=\Delta(E,Q)=0$.
For all $D,E\in\mathcal G$ and $Q\in\mathcal H$ it follows from
\eqref{eq:delta-cocycle} with $U=Q$ that
\begin{equation}\label{eq:delta-right}
 \Delta(D,EQ)=\Delta(D,E).
\end{equation}

For $P\in\mathcal H$, \eqref{eq:normal-H} implies
$E^{-1}PE\in\mathcal H$. Thus by \eqref{eq:delta-right},
\[
 \Delta(D,PE)=\Delta\bigl(D,E(E^{-1}PE)\bigr)=\Delta(D,E).
\]
Applying \eqref{eq:delta-cocycle} to $(D,P,E)$ and using
$\Delta(D,P)=0$, we get
\begin{equation}\label{eq:delta-add}
 \Delta(DP,E)=\Delta(D,PE)+\Delta(P,E)
             =\Delta(D,E)+\Delta(P,E).
\end{equation}
For each $E\in\mathcal G$, \eqref{eq:delta-add} implies that
$P\mapsto\Delta(P,E)$ is a homomorphism from $\mathcal H$ to $(\R,+)$
and hence vanishes on commutators. By Lemma~\ref{lem:ham-lifts} and
Banyaga's theorem \cite{Banyaga78}, $\mathcal H$ is perfect.
Thus $\Delta(P,E)=0$ for all $P\in\mathcal H$ and $E\in\mathcal G$.

Write $D=LP$ and $E=MQ$ as in \eqref{eq:ham-factors}.
By \eqref{eq:delta-add} and \eqref{eq:delta-right},
\[
 \Delta(D,E)=\Delta(LP,MQ)=\Delta(L,MQ)=\Delta(L,M).
\]
This proves \eqref{eq:delta-affine} for arbitrary $D,E$.

Suppose now that $DE=ED$. By \eqref{eq:mean-product}, $LM=ML$.
Since $S_{DE}=S_{ED}$ and $S_{LM}=S_{ML}$, it follows from
\eqref{eq:comm}, \eqref{eq:delta} and \eqref{eq:delta-affine} that
\[
 c(D,E)=\Delta(D,E)-\Delta(E,D)
       =\Delta(L,M)-\Delta(M,L)=c(L,M).
 \qedhere
\]
\end{proof}

\section{Aperiodicity and simultaneous conjugacy}\label{sec:action}

In Sections~\ref{sec:lifts}--\ref{sec:proof-action} we assume that
$F,G$ satisfy the hypotheses of Theorem~\ref{thm:action}(i).

\subsection{Lifts and mean displacements}\label{sec:lifts}

Let $\widetilde F,\widetilde G$ be as in \eqref{eq:mean-data}.
Since $FG=GF$ on $\T^2$, we have
$\widetilde F\widetilde G(z)-\widetilde G\widetilde F(z)\in\Z^2$
for all $z\in\R^2$, so the difference is constant by continuity.
The two compositions have the same linear part $A$. It follows from
\eqref{eq:affine-part} and \eqref{eq:mean-product} that
\begin{equation}\label{eq:lift-difference}
 \begin{aligned}
 \widetilde F\widetilde G-\widetilde G\widetilde F
 &=\langle\widetilde F\widetilde G-\widetilde G\widetilde F\rangle
 =\overline{\widetilde F\widetilde G}-\overline{\widetilde G\widetilde F}\\
 &=\overline{\widetilde F}\,\overline{\widetilde G}
   -\overline{\widetilde G}\,\overline{\widetilde F}
 =(A-I)(\xi,\beta)=(0,\xi),
 \end{aligned}
\end{equation}
and hence $\xi\in\Z$.

For $\ell=(\ell_1,\ell_2)\in\Z^2$, by \eqref{eq:deck} and
\eqref{eq:lift-difference} we have
\[
 \widetilde F(T_\ell\widetilde G)-(T_\ell\widetilde G)\widetilde F
 =\widetilde F\widetilde G-\widetilde G\widetilde F+A\ell-\ell
 =(0,\xi+\ell_1).
\]
Thus $T_\ell\widetilde G$ commutes with $\widetilde F$ if and only
if $\ell_1=-\xi$. In this case
$\langle T_\ell\widetilde G-\Id\rangle=(0,\beta+\ell_2)$.
We take $\widehat G=T_{(-\xi,0)}\widetilde G$. By \eqref{eq:mean-data},
\[
 \widehat G(z)=z+(0,\beta)+g^\circ(z)=b(z)+g^\circ(z),\qquad
 g^\circ=u_G-\langle u_G\rangle .
\]

Let $t=(c,0)$ and $C=T_t$. Then $(\alpha,c)-(A-I)t=(\alpha,0)$.
In the proof of Theorem~\ref{thm:action} we write
\begin{equation}\label{eq:normal-form}
 \begin{aligned}
 F(z)&=C\widetilde F C^{-1}(z)
 =Az+(\alpha,c)-(A-I)t+f^\circ(z-t)=a(z)+f(z),\\
 G(z)&=C\widehat G C^{-1}(z)=z+(0,\beta)+g^\circ(z-t)=b(z)+g(z),
 \end{aligned}
\end{equation}
where $f(z)=f^\circ(z-t)$ and $g(z)=g^\circ(z-t)$.
Since $\widetilde F\widehat G=\widehat G\widetilde F$ and
$\langle f^\circ\rangle=\langle g^\circ\rangle=0$, we have
\begin{equation}\label{eq:liftcomm}
 FG=GF\quad\text{on }\R^2,\qquad \langle f\rangle=\langle g\rangle=0.
\end{equation}
Moreover, $\|f\|_r=\|f^\circ\|_r$ for all $r\ge0$.
As $C$ is a translation, for any $z\in\R^2$ and $n\ge1$ we have
\[
 F^n(Cz)-Cz=C(\widetilde F^n z)-Cz=\widetilde F^n z-z .
\]
Thus $F$ and $\widetilde F$ induce maps on $\T^2$ with the same
periods.

\subsection{A fixed point criterion}

Put $T=T_{(0,1)}$ and define $\pi\colon\R^2\to\R\times\T$ by
$\pi(x,y)=(x,y\bmod 1)$. Since $A^n(0,1)=(0,1)$, we have
$F^nT=TF^n$ by \eqref{eq:deck}. Hence $T_\ell F^n$ commutes
with $T$ for all $n\ge1$ and $\ell\in\Z^2$.

For $K\in\mathcal G$ with $KT=TK$, we have
$K(T^jw)-T^jw=Kw-w$ for every $j\in\Z$. Hence $Kw-w$ is a
continuous function of $\pi(w)$, and
\[
 Z_K\coloneqq\{\pi(w):w\in\R^2,\ Kw=w\}
\]
is closed in $\R\times\T$. Note that
\begin{align*}
 \pi(w)\in Z_K &\iff Kw=w,\\
 \pi(Kw)=\pi(w) &\iff Kw-w\in\{0\}\times\Z.
\end{align*}

\begin{lemma}\label{lem:fixed}
Let $K,G\in\mathcal G$ and suppose that $K,G,T$ commute pairwise
on $\R^2$. If $Z_K$ is compact and
\[
 c(K,T)\ne0,\qquad \frac{c(K,G)}{c(K,T)}\notin\mathbb Q ,
\]
then $K$ has no fixed point in $\R^2$.
\end{lemma}

\begin{proof}
Suppose that $Kw_0=w_0$ for some $w_0\in\R^2$ and put
$w_j=G^jw_0$ for $j\in\Z$. Since $GT=TG$, the points $\pi(w_j)$
form an orbit of the map induced by $G$ on $\R\times\T$.
Moreover,
\[
 Kw_j=KG^jw_0=G^jKw_0=w_j,\qquad \pi(w_j)\in Z_K .
\]

Let $\delta=c(K,T)$ and $\rho=c(K,G)/\delta$.
Since $\dd S_T=T^*\theta-\theta=0$, $S_T$ is constant.
For $Kw=w$ we also have $S_G(Kw)=S_G(w)$. Thus by \eqref{eq:comm},
\begin{equation}\label{eq:action-shifts}
 \begin{aligned}
 S_K(Gw)-S_K(w)&=c(K,G)=\delta\rho &&\text{if }Kw=w,\\
 S_K(Tw)-S_K(w)&=c(K,T)=\delta &&\text{for all }w\in\R^2.
 \end{aligned}
\end{equation}

Write $K=(X,Y)$. Let $v_K(x,y)=Y(x,y)-y$ and $U=S_K-xv_K$.
By \eqref{eq:action},
\[
 \dd U
 =X\,\dd Y-x\,\dd y-(Y-y)\,\dd x-x(\dd Y-\dd y)
 =(X-x)\,\dd Y-(Y-y)\,\dd x .
\]
In particular, $U(w)=S_K(w)$ and $\dd U(w)=0$ whenever $Kw=w$.

Since $KT=TK$, we have $v_K\circ T=v_K$ and hence
$U\circ T=U+\delta$ by \eqref{eq:action-shifts}.
As $\delta\ne0$, $U/\delta$ induces a smooth map
$\Phi\colon\R\times\T\to\T$ given by
\begin{equation}\label{eq:Phi}
 \Phi(\pi(w))=\frac{U(w)}{\delta}\pmod1 .
\end{equation}
We have $\dd\Phi=0$ on $Z_K$. Since $U(w_j)=S_K(w_j)$ for every $j\in\Z$,
\eqref{eq:Phi} and \eqref{eq:action-shifts} imply
\[
 \Phi(\pi(w_{j+1}))-\Phi(\pi(w_j))
 =\frac{S_K(Gw_j)-S_K(w_j)}{\delta}
 =\rho\pmod1 .
\]
Thus $\Phi(\pi(w_j))=\Phi(\pi(w_0))+j\rho$ in $\T$.
Since $\rho$ is irrational and $\Phi(Z_K)$ is compact,
\[
 \T=\overline{\{\Phi(\pi(w_0))+j\rho:j\in\Z\}}
 \subset\Phi(Z_K)\subset\Phi(\{z\in\R\times\T:\dd\Phi(z)=0\}),
\]
which contradicts Sard's theorem, as the critical values of $\Phi$
form a set of measure zero.
\end{proof}

\subsection{Proof of Theorem~\ref{thm:action}}\label{sec:proof-action}

\begin{proof}[Proof of \textup{(i)}]
Suppose that $F$ has a periodic point on $\T^2$. Then there exist
$z\in\R^2$, an integer $n\ge1$ and $(m,p)\in\Z^2$ such that
$F^nz=z+(m,p)$. Let
\[
 K=T_{(-m,-p)}F^n,\qquad \delta=n\alpha-m .
\]
Then $Kz=z$, and $\delta\ne0$ since $\alpha$ is irrational.
By \eqref{eq:deck} and \eqref{eq:liftcomm}, $F$ commutes
with $T$ and $G$. Moreover, $G$ commutes with all integer
translations. Hence $K,G,T$ commute pairwise.

Put $v_K(x,y)=\pi_2K(x,y)-y$. For $(i,j)\in\Z^2$, \eqref{eq:deck} implies
\[
 v_K(x+i,y+j)=v_K(x,y)+ni.
\]
Thus $v_K-nx$ is periodic. For any $\pi(x,y)\in Z_K$ we have
$K(x,y)=(x,y)$, and hence
\[
 n|x|=|v_K(x,y)-nx|\le\|v_K-nx\|_0 .
\]
Consequently $Z_K\subset[-R,R]\times\T$ with
$R=\|v_K-nx\|_0/n$. Since $Z_K$ is closed, it is compact.

By \eqref{eq:affine-part} and \eqref{eq:liftcomm}, we have
$\overline F=a$ and $\overline G=b$. It follows from \eqref{eq:mean-product}
that
\[
 \begin{aligned}
 \overline K(x,y)
 &=T_{(-m,-p)}a^n(x,y)
 =\left(x+\delta,\,y+\sum_{j=0}^{n-1}(x+j\alpha)-p\right)\\
 &=\left(x+\delta,\,y+nx+\tfrac{n(n-1)}2\alpha-p\right).
 \end{aligned}
\]
Taking $(E,t)=(G,\beta)$ and $(T,1)$ in \eqref{eq:vertical},
we obtain
\begin{equation}\label{eq:KG}
 c(K,G)=c(\overline K,b)=\delta\beta,\qquad
 c(K,T)=c(\overline K,T)=\delta .
\end{equation}
Thus $c(K,T)\ne0$ and $c(K,G)/c(K,T)=\beta\notin\mathbb Q$.
Lemma~\ref{lem:fixed} implies that $K$ has no fixed point in $\R^2$,
contradicting $Kz=z$.
\end{proof}

\begin{proof}[Proof of \textup{(ii)}]
Suppose now that $\alpha$ is Diophantine and
$\|f^\circ\|_{r_0}<\varepsilon_0$. By \textup{(i)}, $F$ has no
periodic points. From \eqref{eq:normal-form} and \eqref{eq:liftcomm}
we obtain
\[
 \langle f\rangle=0,\qquad
 \|f\|_{r_0}=\|f^\circ\|_{r_0}<\varepsilon_0 .
\]
It follows from Theorem~\ref{thm:single} and \eqref{eq:lift} that
there exists a smooth area-preserving diffeomorphism $H=\Id+h$
of $\R^2$ such that $h$ is periodic and $HF=aH$.

Let $g_H=HGH^{-1}-b$. Since $H$ and $G$ commute with integer
translations, $g_H$ is periodic. By \eqref{eq:affine-part} and
\eqref{eq:mean-product},
\begin{equation}\label{eq:center}
 b+\langle g_H\rangle=\overline{HGH^{-1}}
 =\overline H\,\overline G\,(\overline H)^{-1}
 =T_{\langle h\rangle}\,b\,T_{-\langle h\rangle}=b .
\end{equation}

In particular, $\langle g_H\rangle=0$. By \eqref{eq:liftcomm}
and \eqref{eq:lift}, $b+g_H$ commutes with $a$ on $\R^2$, whence
\[
 a\circ b+Ag_H
 =a\circ(b+g_H)
 =(b+g_H)\circ a
 =b\circ a+g_H\circ a .
\]
As $a\circ b=b\circ a$, this means that $g_H\circ a=Ag_H$,
or equivalently,
\begin{equation}\label{eq:components}
 (g_H)_1\circ a=(g_H)_1,\qquad (g_H)_2\circ a=(g_H)_1+(g_H)_2 .
\end{equation}
Since $\alpha$ is irrational, $a$ is uniquely ergodic
\cite[Section~2.4]{AFU}. Every continuous $a$-invariant function
is constant almost everywhere and hence everywhere by full support
of $\lambda$. By \eqref{eq:components} and \eqref{eq:center},
$(g_H)_1=\langle(g_H)_1\rangle=0$. Now $(g_H)_2\circ a=(g_H)_2$,
which implies $(g_H)_2=\langle(g_H)_2\rangle=0$ as well.

Hence $HFH^{-1}=a$ and $HGH^{-1}=b$. By \eqref{eq:normal-form},
for $C=T_{(c,0)}$ we have
\[
 (HC)\widetilde F(HC)^{-1}=a,\qquad
 (HC)\widehat G(HC)^{-1}=b .
\]
Since $\widehat G$ and $\widetilde G$ induce the same map on
$\T^2$, $HC$ conjugates the original pair to $(a,b)$ on $\T^2$.
Moreover, $HC$ is area-preserving and homotopic to the identity,
as are $H$ and $C$.
\end{proof}

\begin{remark}
Let $F,G$ be commuting smooth area-preserving diffeomorphisms of
$\T^2$ with $G$ homotopic to the identity. Suppose that
$F_*=BAB^{-1}$ in the standard basis of $H_1(\T^2,\Z)$ for some
$B\in\mathrm{GL}(2,\Z)$. Since $B^*\omega=(\det B)\omega$,
both $B^{-1}FB$ and $B^{-1}GB$ preserve $\omega$. Moreover,
\[
 (B^{-1}FB)_*=B^{-1}F_*B=A,\qquad (B^{-1}GB)_*=B^{-1}G_*B=I .
\]
If $\alpha$ and $\beta$ in \eqref{eq:mean-data} for
$(B^{-1}FB,B^{-1}GB)$ are irrational, it follows from
Theorem~\ref{thm:action}(i) that $B^{-1}FB$ and hence $F$ have
no periodic points.
\end{remark}

\subsection{Proof of Corollary~\ref{cor:kam}}\label{sec:corollary}

\begin{proof}
Suppose first that $\alpha$ is Diophantine. With $r_0,\varepsilon_0$
as in Theorem~\ref{thm:single}, set $\varepsilon=\varepsilon_0/2$.
Let $F=a+f$ and $G=b+g$ be smooth area-preserving diffeomorphisms
satisfying \eqref{eq:DFS} for some $r\ge r_0$.
Since $\langle f\rangle=\langle g\rangle=0$, we have $c=\xi=0$ in
\eqref{eq:mean-data}. Hence $f^\circ=f$ and
$\|f^\circ\|_{r_0}\le\|f\|_r\le\varepsilon<\varepsilon_0$.
It follows from Theorem~\ref{thm:action}(ii) that $(F,G)$ is
conjugate to $(a,b)$ by a smooth area-preserving diffeomorphism $H$.
Since $H$ is homotopic to the identity, it has a lift of the form
$\Id+h$ with $h$ periodic.

For the converse, suppose that $\alpha$ is Liouville.
Let $\varphi\in C^\infty(\T,\R)$ with $\int_\T\varphi(x)\,\dd x=0$.
As in \cite[Section~1.5]{DFS}, consider
\[
 F_\varphi(x,y)=(x+\alpha,y+x+\varphi(x)).
\]
Since $\varphi$ depends only on $x$, we have $F_\varphi b=bF_\varphi$
and $\det DF_\varphi(x,y)=1$. Thus $F_\varphi$ preserves area.

Suppose that $HF_\varphi=aH$ on $\T^2$ for a smooth diffeomorphism
$H$ homotopic to the identity. For any lift $H=\Id+(h_1,h_2)$,
$HF_\varphi-aH$ takes values in $\Z^2$ and is constant by continuity.
Thus there exist $n_1,n_2\in\Z$ such that
\[
 h_1\circ F_\varphi-h_1=n_1,\qquad
 h_2\circ F_\varphi-h_2+\varphi-h_1=n_2 .
\]

Write $\bar h_i(x)=\int_\T h_i(x,y)\,\dd y$. The substitution
$y'=y+x+\varphi(x)$ yields
\[
 \int_\T h_i(F_\varphi(x,y))\,\dd y
 =\int_\T h_i(x+\alpha,y')\,\dd y'=\bar h_i(x+\alpha).
\]
Consequently,
\begin{align}
 \bar h_1(x+\alpha)-\bar h_1(x)&=n_1,\label{eq:circle-x}\\
 \varphi(x)+\bar h_2(x+\alpha)-\bar h_2(x)&=n_2+\bar h_1(x).
 \label{eq:circle-y}
\end{align}
By \eqref{eq:circle-x} and translation invariance of Lebesgue measure,
\[
 n_1=\int_\T\big(\bar h_1(x+\alpha)-\bar h_1(x)\big)\,\dd x=0 .
\]
Thus $\bar h_1(x+\alpha)=\bar h_1(x)$. By continuity of $\bar h_1$
and density of the orbits of the irrational rotation,
$\bar h_1$ is constant on $\T$.
By \eqref{eq:circle-y}, $n_2+\bar h_1=\int_\T\varphi(x)\,\dd x=0$.
Thus $\psi=-\bar h_2\in C^\infty(\T,\R)$ satisfies
\begin{equation}\label{eq:circle}
 \psi(x+\alpha)-\psi(x)=\varphi(x).
\end{equation}

For each $m\in\Z\setminus\{0\}$, \eqref{eq:circle} implies
\[
 \widehat\psi(m)=\frac{\widehat\varphi(m)}{\ee^{2\pi\ii m\alpha}-1}.
\]
Following the proof of \cite[Proposition~2.3]{AK}, we choose
$\varphi$ so that $\widehat\varphi(m)=\ee^{2\pi\ii m\alpha}-1$
for infinitely many positive integers $m$.

For each integer $j\ge1$ there are arbitrarily large positive
integers $q$ with $|\ee^{2\pi\ii q\alpha}-1|\le q^{-j}$.
Otherwise \eqref{eq:dio} would hold with $\tau=j$ and $\gamma=1$
for all sufficiently large $|m|$. For the finitely many remaining
$m\ne0$ we have $\ee^{2\pi\ii m\alpha}\ne1$ by irrationality.
Thus \eqref{eq:dio} would hold for some $\gamma>0$ and $\tau=j$,
contrary to the assumption that $\alpha$ is Liouville.

Choose positive integers $q_1<q_2<\cdots$ such that
$0<|c_j|\le q_j^{-j}$, where $c_j=\ee^{2\pi\ii q_j\alpha}-1$.
For each~$j\ge1$ define $\varphi_j\colon\T\to\R$ by
\[
 \varphi_j(x)=c_j\ee^{2\pi\ii q_jx}
                 +\overline{c_j}\ee^{-2\pi\ii q_jx}.
\]
For integers $r\ge0$ and $j\ge r+2$, it follows from $q_j\ge j$ that
\[
 \sup_{x\in\T}|\varphi_j^{(r)}(x)|
 \le 2(2\pi q_j)^r|c_j|\le 2(2\pi)^r q_j^{r-j}
 \le 2(2\pi)^r j^{-2}.
\]
Thus $\sum_{j\ge1}\varphi_j^{(r)}$ converges absolutely and uniformly
for every $r\ge0$. In particular, $\varphi=\sum_{j\ge1}\varphi_j$
belongs to $C^\infty(\T,\R)$ and $\widehat\varphi(0)=0$.
For each $j\ge1$ we have
\[
 \widehat\varphi(q_j)=c_j,\qquad
 \widehat\varphi(-q_j)=\overline{c_j}.
\]

For any $t\in\R\setminus\{0\}$, a smooth solution $\psi$ of
\eqref{eq:circle} with $t\varphi$ in place of $\varphi$ would satisfy
\[
 \widehat\psi(q_j)
 =\frac{t\widehat\varphi(q_j)}{\ee^{2\pi\ii q_j\alpha}-1}
 =\frac{tc_j}{c_j}=t\quad\text{for every }j\ge1,
\]
contrary to $\widehat\psi(q_j)\to0$ as $j\to\infty$.
Hence $F_{t\varphi}$ cannot be conjugated to $a$ by a smooth
diffeomorphism homotopic to the identity.

Given an integer $r\ge1$ and $\varepsilon>0$, choose $t\in\R$ with
$0<|t|\le\varepsilon/\|\varphi\|_r$. Then
\[
 \|F_{t\varphi}-a\|_r=|t|\,\|\varphi\|_r\le\varepsilon.
\]
Thus $(F_{t\varphi},b)$ satisfies \eqref{eq:DFS}, and $(a,b)$ is not KAM-rigid.
\end{proof}

Since $\pi_1F_{t\varphi}^n(x,y)=x+n\alpha$ for every $n\ge1$,
$F_{t\varphi}$ has no periodic points. Since
$F_{t\varphi}\to a$ in $C^\infty$ as $t\to0$, this also shows that
Theorem~\ref{thm:single} fails for Liouville $\alpha$.

\bibliographystyle{amsplain-doi}
\bibliography{references}
\end{document}